\documentclass[12pt]{amsart}
\usepackage{amssymb}
\usepackage[hidelinks]{hyperref}
\allowdisplaybreaks[1]
\numberwithin{equation}{section}
\newtheorem{thm}{Theorem}[section]
\newtheorem{cor}[thm]{Corollary}
\newtheorem{lem}[thm]{Lemma}
\newtheorem{pro}[thm]{Proposition}
\newcommand{\R}{\mathbb R}
\newcommand{\HH}{\mathbb H}
\newcommand{\diver}{\operatorname{div}}
\newcommand{\spt}{\operatorname{spt}}
\newcommand{\HHm}{\mathcal H}

\title[Meeks' connected graph conjecture]{On Meeks' connected graph conjecture}
\author[H.~Qiu]{Hongbing Qiu}
\address{School of Mathematics and Statistics, Wuhan University, Wuhan
430072, P. R. China}
\email{hbqiu@whu.edu.cn}
\author[J.~Yin]{Jiabin Yin}
\address{School of Mathematics and Statistics, Xinyang Normal University, Xinyang
464000, P. R. China}
\email{jiabinyin@126.com}
\date{}

\begin{document}
\begin{abstract}
We study Meeks' connected graph conjecture for solutions of the minimal
surface equation with continuous zero boundary values on open subsets
of $\R^n$. We prove that, in every dimension $n\ge2$, such a solution
is nonzero on at most two components of its domain, and that this
bound is sharp. Moreover, a nonzero component on which the solution has sublinear
growth is the only nonzero component, and a solution of sublinear
growth on its entire domain does not change sign. In geometric terms,
the graph of such a solution has at most two nonplanar components, and
it is connected if the solution has sublinear growth and the graph has
no planar components.
\end{abstract}
\maketitle

\section{Introduction}

Let $n\ge2$ and let $D$ be a possibly disconnected open subset of
$\R^n$. We consider solutions $u\in C^2(D)\cap C^0(\overline D)$ of
the minimal surface equation with zero boundary values,
\begin{equation}\label{eq:mse}
 \diver\left(\frac{Du}{\sqrt{1+|Du|^2}}\right)=0
 \quad\text{in }D,\qquad u=0\quad\text{on }\partial D.
\end{equation}
Throughout the paper, a \emph{domain} is a nonempty connected open
set. We call a component of $D$ \emph{nonzero} if $u$ does not vanish
identically on it. For every component $D'$ of $D$ we have
$\partial D'\subset\partial D$, since $D'$ is open and relatively
closed in $D$. Thus, if $D'$ is bounded, the maximum principle
\cite[Theorem~3.1]{GilbargTrudinger}, applied to $u$ and $-u$, gives
$u\equiv0$ on $D'$.
In particular, every nonzero
component is unbounded.

Meeks \cite{Meeks} proposed the connected graph
conjecture for minimal graphs with zero boundary values over proper,
possibly disconnected, open subsets of $\R^n$. He asked whether every
such graph has at most two nonplanar components and whether sublinear
growth implies connectedness. For minimal graphs in $\R^3$ over open
subsets of $\R^2$, Meeks and P\'erez \cite{MP}
stated the second assertion with an explicit additional hypothesis: a
graph of sublinear growth is conjectured to be connected provided that
none of its components is planar. The example following
Corollary~\ref{cor:conj} shows that this hypothesis is necessary.

In their proof of the uniqueness of the helicoid, Meeks and Rosenberg
\cite{MeeksRosenberg} showed that only finitely many pairwise disjoint
domains in $\R^n$ can support positive solutions of \eqref{eq:mse}
whose gradients satisfy a common bound. Li and Wang \cite{LiWang}
removed the gradient hypothesis and obtained an upper bound depending
only on $n$. Tkachev \cite{Tkachev} subsequently sharpened this bound
to $e(n+1)^2$ for $n\ge 3$ and to three for $n=2$. His planar argument compares the angular density of a graph with that
of its base domain $G$: if $\R^2\setminus\overline G$ has an unbounded
component, then the graph has angular density at least $\pi$, and the
comparison yields the lower bound $2$ for the angular density of $G$.
Since the angular densities of pairwise disjoint planar domains sum
to at most $2\pi$, there can be at most three such domains.

In dimension two, the upper bound can be improved from three to two
under suitable growth or curvature assumptions. Spruck
\cite{Spruck} showed that if an admissible solution has
order of growth $\alpha$, then the asymptotic angle of its domain is
at least $\pi/\alpha$. He deduced that at most two pairwise disjoint
domains can support admissible solutions. Moreover, if one of the solutions has order strictly less than one,
then no disjoint domain can support a second admissible solution. Zhou \cite{Zhou} obtained the bound of two under the assumption that
the Gaussian curvature of each graph tends to zero at infinity.
He also stated the same bound for graphs of sublinear growth
\cite[Corollary~1.2]{Zhou}. 

Benedetti and Nelli \cite{BenedettiNelli} gave two further criteria
for the bound of two in terms of the growth of the height functions.
In base dimensions $2\le n\le6$,
they proved the bound of two under the following condition: for some
ball $B_R(p)\subset\R^n$, the maximum of each height over the
intersection of the corresponding domain with $\partial B_R(p)$ is at
least $c_nR$, where $c_n>0$ depends only on $n$. In the planar case,
they also obtained the bound of two when the upper limit of $u(x)/|x|$
as $|x|\to\infty$ lies below a prescribed threshold for every graph,
or below a smaller threshold for at least one graph.
Weitsman \cite{Weitsman}
showed that if three minimal graphs with zero boundary values existed
over pairwise disjoint simply connected planar domains, then the radial
maximum of each height would satisfy both a linear upper bound and a
linear lower bound at all sufficiently large radii.

Our main theorem rules out such a triple in every base dimension
$n\ge 2$, without any assumption on the topology of the domains or
the growth of the solutions. More precisely, there are at most two
nonzero components, and this bound is sharp. If the solution has
sublinear growth on even one nonzero component, then that component
is the only nonzero one. Here we say that $u$ has \emph{sublinear
growth} on $D'\subset D$ if
\begin{equation}\label{eq:sublinear}
  \lim_{\substack{|x|\to\infty\\ x\in D'}}
  \frac{|u(x)|}{|x|}=0.
\end{equation}

\begin{thm}\label{thm:main}
Let $n\ge2$, let $D\subset\R^n$ be open, and let
$u\in C^2(D)\cap C^0(\overline D)$ solve \eqref{eq:mse}.
\begin{enumerate}
\item The set $D$ has at most two nonzero components.
The bound is attained by a solution whose graph has two
nonplanar components.
\item If $u$ has sublinear growth on a nonzero component $D'$ of $D$,
then $D'$ is the only nonzero component of $D$. In particular, if $u$
has sublinear growth on $D$, then $D$ has at most one nonzero component.
If, in addition, $D$ is nonempty and all its components are nonzero,
then $D$ and the graph of $u$ are connected.
\end{enumerate}
\end{thm}

In geometric terms, Theorem~\ref{thm:main} yields the following
form of the connected graph conjecture. We call a component of the
graph \emph{planar} if it is contained in an affine hyperplane of
$\R^{n+1}$.

\begin{cor}\label{cor:conj}
Let $D\subsetneq\R^n$ be a nonempty open set and let $\Sigma$
be the graph of a solution $u$ as in Theorem~\ref{thm:main}.
\begin{enumerate}
\item The graph $\Sigma$ has at most two nonplanar components.
\item If $u$ has sublinear growth, then
every planar component of $\Sigma$ lies in $\{x_{n+1}=0\}$,
and $\Sigma$ has at most one nonplanar component. In particular,
if $\Sigma$ has no planar components, then it is connected.
\end{enumerate}
\end{cor}

The hypothesis on planar components cannot be omitted from the
connectedness assertion of Corollary~\ref{cor:conj}\,(2). For instance,
let $D=\R^2\setminus\{|x|=1\}$, and let $u=0$ in the unit disk and
$u(x)=\operatorname{arcosh}|x|$ outside it. For $r=|x|>1$, the radial
derivative $u_r$ satisfies $\frac{ru_r}{\sqrt{1+u_r^2}}=1$, so the
exterior graph, which is half of a catenoid, solves the minimal
surface equation. Its height vanishes continuously on the unit circle
and grows logarithmically. Thus $u$ has 
sublinear growth, but its graph is disconnected:
the component over the unit disk lies in the plane $\{x_3=0\}$,
whereas the exterior component is nonplanar.

Applying Theorem~\ref{thm:main}\,(2) to the open set where $u\ne0$,
we obtain the following conclusion on the sign of $u$. For admissible
planar solutions of order less than one, this conclusion was proved by
Spruck \cite[Theorem~1.5]{Spruck}.

\begin{cor}\label{cor:sign}
Let $D$ and $u$ be as in Theorem~\ref{thm:main}.
If $u$ has sublinear growth, then $u$ does not change sign in $D$.
\end{cor}

The proof of Theorem~\ref{thm:main} begins with a reduction to positive
solutions on domains whose boundaries are regular level sets of the
original solutions and on which the reduced solutions vanish
(Lemma~\ref{lem:reduction}). The subgraph of each reduced solution is
calibrated in the upper half-space $\HH=\R^n\times(0,\infty)$ and is
therefore inward minimizing there (Lemma~\ref{lattice}). Following Naff
and Zhu \cite{NZ}, we equip $\HH$ with the dilation-invariant hyperbolic
metric. Given two such subgraphs, we show that the product of the height
function on the first graph and a suitable nonincreasing function of the
hyperbolic distance to the second subgraph is weakly subharmonic on the
first graph (Lemma~\ref{lem:hypdist}).

To prove part~(1), suppose that there are three nonzero components.
A doubling argument for the $L^2$ norms of these subharmonic functions,
combined with Lemma~\ref{thick}, yields a common sequence of dilations along which
the three subgraphs converge to pairwise disjoint, inward minimizing
limit subgraphs. The hyperbolic distance between each pair of limits
is attained (Proposition~\ref{common}). If two limits touch, a strong
maximum principle applied to a separating perimeter minimizer shows that
their supports contain a common vertical line
(Lemma~\ref{zerocontact}). If two limits are at positive distance,
the equality case in the distance comparison shows that each of their
supports contains the intersection of a hyperplane with $\HH$
(Lemma~\ref{lem:posdist}). In either case, the projection of each
limit contains, up to a null set, the base of a nonempty vertical
cylinder that is inward minimizing in $\R^{n+1}$
(Proposition~\ref{cyl}). Since the three projections are pairwise
disjoint up to null sets, so are the corresponding cylinders.
This contradicts Lemma~\ref{sep}, which allows at most two pairwise
disjoint nonempty inward minimizing sets in $\R^{n+1}$.

For part~(2), it suffices to apply the doubling argument to a single
pair of components. For arbitrarily large $R$, Lemma~\ref{thick}
gives a point on the first graph whose Euclidean distance from the
origin is at most $2R$ and whose height is at least $cR$, where $c>0$
is independent of $R$. This lower bound contradicts sublinear growth
on the first component.

Section~\ref{pre} collects preliminary results on positive graphs and
perimeter comparison. Section~\ref{distance} introduces the hyperbolic
distance to a subgraph and the associated subharmonic function. In
Section~\ref{sec:common} we choose a common sequence of dilations for
the graphs. Section~\ref{contact} treats pairs of limits at zero and at
positive distance and constructs the corresponding cylinders. Theorem~\ref{thm:main} and the two corollaries are
proved in Section~\ref{sec:cor}.

\section{Positive graphs and perimeter comparison}\label{pre}
\subsection{Reduction to a smooth zero boundary}

We begin with a reduction used in both parts of Theorem~\ref{thm:main}.
In nondivergence form, the equation in \eqref{eq:mse} reads
\[
 \sum_{i,j=1}^n\left(\delta_{ij}-\frac{u_i u_j}{1+|Du|^2}\right)u_{ij}=0.
\]
On every ball compactly contained in $D$, the coefficient matrix is
uniformly positive definite, its least eigenvalue being
$(1+|Du|^2)^{-1}$. Since $u\in C^2(D)$, the coefficients are of class
$C^1$ and hence locally Lipschitz. Interior Schauder regularity
\cite[Theorem~6.17]{GilbargTrudinger} therefore gives
$u\in C^{2,\alpha}_{\mathrm{loc}}(D)$ for $0<\alpha<1$; the
coefficients are then locally of class $C^{1,\alpha}$, and iterating
this argument shows that $u$ is smooth in $D$. We use the level set
truncation described by Weitsman \cite[p.~2, after Theorem~1]{Weitsman},
choosing the level to be a regular value.

\begin{lem}\label{lem:reduction}
Let $D'\subsetneq\R^n$ be a domain and let
$u\in C^2(D')\cap C^0(\overline{D'})$ be a nonzero solution of
\eqref{eq:mse} on $D'$. After replacing $u$ by $-u$ if necessary,
there exist a regular value $\gamma>0$ of $u$ and an unbounded
domain $D$ with
$\overline D\subset D'$ such that $u-\gamma>0$ in $D$ and $u=\gamma$
on $\partial D$. The function $u-\gamma$ still satisfies the minimal
surface equation throughout $D'$. The boundary $\partial D$ is a
nonempty, closed, embedded smooth hypersurface of $\R^n$, possibly
disconnected, and $Du\ne0$ on $\partial D$.
\end{lem}

\begin{proof}
Choose $x_0\in D'$ with $u(x_0)\ne0$; replacing $u$ by $-u$ if
necessary, we may assume that $u(x_0)>0$. By Sard's theorem
\cite[Theorem~6.10]{Lee}, applied to the smooth function $u$, we can
choose a regular value $\gamma$ of $u$ with $0<\gamma<u(x_0)$. Let $D$ be the
component of $\{u>\gamma\}$ containing $x_0$. The set
$\{x\in\overline{D'}:u(x)\ge \gamma\}$ is closed in $\R^n$, because $u$ is
continuous on $\overline{D'}$, and it does not meet $\partial D'$,
where $u=0$. Hence it lies in $D'$, and so does $\overline D$. Since a
component of an open set is relatively closed in that set,
$\overline D\cap\{u>\gamma\}=D$, and therefore $u=\gamma$ on $\partial D$. At
each point of $\partial D$ we have $Du\ne0$, so the implicit function
theorem gives local coordinates in which $u-\gamma$ is one of the
coordinates. In a sufficiently small coordinate ball, the side where
$u>\gamma$ is connected and meets $D$, so it is contained in $D$, whereas
the rest of the ball is disjoint from $D$. Hence, near each of its points,
$\partial D$ coincides with the smooth hypersurface $\{u=\gamma\}$, and $D$
lies on one side of it. The boundary is nonempty because
$D$ is a nonempty open proper subset of the connected space $\R^n$. If
$D$ were bounded, $u-\gamma$ would attain its positive maximum over
$\overline D$ at a point of $D$, and the strong maximum principle
\cite[Theorem~3.5]{GilbargTrudinger} would force it to be constant on
$D$, contrary to its boundary values.
\end{proof}

We call the graph of the shifted solution $u-\gamma$ over the domain $D$
obtained in Lemma~\ref{lem:reduction} a \emph{reduced positive graph},
and we continue to denote its height by $u$. Thus $D\subsetneq\R^n$ is
an unbounded domain, and the height $u$ extends as a smooth solution
of the minimal surface equation to an open neighborhood of
$\overline D$; it is positive in $D$ and vanishes, with nonzero
gradient, on the regular level hypersurfaces forming $\partial D$. The
reduction preserves disjointness, since each new domain lies in the
original one. On the new domain the shifted height is strictly less
than the absolute value of the original solution, so the reduction
also preserves sublinear growth.

The extension by zero of a reduced height is locally Lipschitz on
$\R^n$, since near each boundary point it is the positive part of a
smooth solution. We write $B_r(x)$ for the open ball in $\R^n$ of
radius $r$ centered at $x$, and $B_r=B_r(0)$.

Points of $\R^{n+1}$ are written as $X=(x,z)$ with $x\in\R^n$, and, as
above, $\HH=\R^n\times(0,\infty)$. We write $\mathbb B_r(X)$ for the open
Euclidean ball in $\R^{n+1}$ of radius $r$ centered at $X$, and
$\mathbb B_r=\mathbb B_r(0)$. Throughout, $c$ and $C$, possibly with
subscripts or primes, denote positive constants depending only on the indicated
quantities; their values may change from line to line. For a reduced
positive graph $\Sigma$, the area estimate of Li and Wang
\cite[Lemma~1]{LiWang} reads
\begin{equation}\label{area}
 \HHm^n(\Sigma\cap\mathbb B_R)\le C_n R^n .
\end{equation}
For the reader's convenience we recall the argument. Take a cutoff
function $\eta\in C_c^\infty(B_{2R})$ with $0\le\eta\le1$, $\eta=1$ on
$B_R$, and $|D\eta|\le\frac2R$. The function $\eta\min\{u,R\}$ has zero
trace on $\partial D$: for $\tau>0$ the function
$\eta\min\{(u-\tau)_+,R\}$ has compact support in $D$, it converges to
$\eta\min\{u,R\}$ in $W^{1,2}(D)$ as $\tau\downarrow0$ by dominated
convergence, and each such function can be approximated by smooth
functions with compact support in $D$. Testing \eqref{eq:mse} with
$\eta\min\{u,R\}$ and using $|Du|\le\sqrt{1+|Du|^2}$ in the term
containing $D\eta$, we obtain
\[
 \int_{D\cap B_R\cap\{u<R\}}
 \frac{|Du|^2}{\sqrt{1+|Du|^2}}\,dx
 \le R\int_{B_{2R}}|D\eta|\,dx\le C_n R^n .
\]
Estimate \eqref{area} now follows from the area formula and the
inequality $\sqrt{1+|Du|^2}\le 1+\frac{|Du|^2}{\sqrt{1+|Du|^2}}$, since
$\Sigma\cap\mathbb B_R$ lies over $D\cap B_R\cap\{u<R\}$.

\subsection{Inward perimeter comparison}
In perimeter comparisons, sets are identified up to null sets, and a
set is called nonempty if it has positive measure. For a measurable set
$E$ we write $\spt\chi_E$ for its \emph{support}, the closed set of
points $X$ such that every ball centered at $X$ meets $E$ in positive
volume, and $\spt|D\chi_E|$ for its \emph{perimeter support}. For a
locally perimeter minimizing set $\mathcal C$ (see below), we use the
representative for which $\partial\mathcal C=\spt|D\chi_{\mathcal C}|$. All supports and boundaries are taken
relative to the ambient open set. By a \emph{subgraph} we mean a set
$\{(x,z):0<z<v(x)\}$, where $v$ is measurable with values in
$[0,\infty]$; its \emph{projection} is the set $\{v>0\}$, defined up
to a null set. A set $E\subset\HH$ of locally finite perimeter is
called \emph{inward minimizing} if
\begin{equation}\label{inward}
 P(E;U)\le P(G;U)
\end{equation}
whenever $U\Subset\HH$ is open, $G\subset E$, and $E\setminus G$ is
compactly supported in $U$, that is, contained up to a null set in a
compact subset of $U$. Here $P(E;U)$ denotes the perimeter of $E$
in $U$. Unless otherwise specified, every ball or open set in which we
compare perimeters contains the modification compactly. The same
definitions apply with $\HH$ replaced by $\R^{n+1}$. A set is called
\emph{locally perimeter minimizing} if \eqref{inward} holds for
arbitrary compactly supported modifications $G$ of $E$, not only for
inward ones. For locally perimeter minimizing sets we use the two-sided
volume density estimates and the local perimeter bounds of Maggi
\cite[Theorem~21.11]{Maggi}. Their perimeter supports have a dense,
relatively open regular part, which is a smooth minimal hypersurface
\cite[Theorem~26.5 and Section~27.2]{Maggi}. In ambient dimension $n+1$,
the singular set is empty for $n\le6$ and has Hausdorff dimension at
most $n-7$ for $n\ge7$ \cite[Theorem~28.1]{Maggi}. Finally, we say that
closed sets $F_m\subset\HH$ converge \emph{locally in the Hausdorff
sense} to a closed set $F\subset\HH$ if every limit in $\HH$ of a
sequence of points $X_{m_k}\in F_{m_k}$, where $m_k\to\infty$, belongs
to $F$, and every point of $F$ is the limit of a sequence of points
$X_m\in F_m$.

\begin{lem}\label{lattice}
The subgraph of every reduced positive graph is inward minimizing in
$\HH$. Finite unions of inward minimizing sets are inward minimizing.
If $E_j\to E$ locally in $L^1$, where each $E_j$ is inward minimizing
in an open set $U_j$ and the sets $U_j$ exhaust the ambient space (that is,
every compact subset of the ambient space lies in $U_j$ for all
sufficiently large $j$), then $E$ is inward minimizing. Every inward minimizing set $E$ in $\HH$
satisfies
\begin{equation}\label{density}
 |E\cap\mathbb B_r(X)|\ge c_n r^{n+1}\qquad
 (X\in\spt\chi_E,\ \overline{\mathbb B_r(X)}\subset\HH),
\end{equation}
and the same estimate holds for every $r>0$ for inward minimizing sets
in $\R^{n+1}$.
\end{lem}

\begin{proof}
Let $E$ be the subgraph of a reduced positive graph with height $u$
over $D$. The upward unit normal $\frac{(-Du,1)}{\sqrt{1+|Du|^2}}$,
extended to $D\times\R$ independently of $z$, is divergence free, and
it calibrates the upper boundary of $E$. Let $G\subset E$ be such that
$E\setminus G$ is contained in a compact set $K\subset U\Subset\HH$.
Since $u$ vanishes continuously on $\partial D$, the set
$\overline E\cap K$ projects into a compact subset of $D$. Let $N$ be
the calibrating field multiplied by a smooth cutoff function with
values in $[0,1]$ and compact support in $(D\times(0,\infty))\cap U$
that equals one near $\overline E\cap K$. Then $\int_U(\chi_E-\chi_G)\diver N=0$, so by the
Gauss--Green formula \cite[Theorem~15.9]{Maggi} the fluxes of $N$
through $\partial^*E$ and $\partial^*G$ agree. Outside $K$ their
contributions cancel, while in $K$ we have $N\cdot\nu_E=1$ on
$\partial^*E$ and $N\cdot\nu_G\le1$ on $\partial^*G$. This gives
\eqref{inward}.

Let $E$ be inward minimizing and let $G$ have locally finite
perimeter. The perimeter inequality for unions and intersections
\cite[Lemma~12.22]{Maggi} implies
\begin{equation}\label{clip}
 P(G\cup E;U)\le P(G;U)
 \quad\text{if } E\setminus G\text{ is compactly supported in } U .
\end{equation}
Indeed,
\[
 P(G\cup E;U)+P(G\cap E;U)\le P(G;U)+P(E;U),
 \qquad P(E;U)\le P(G\cap E;U),
\]
where the second inequality is \eqref{inward} applied to
$G\cap E\subset E$. If $E$ is a finite union of inward minimizing sets,
repeated application of \eqref{clip} to the individual sets shows that
\eqref{clip} holds for $E$; taking $G\subset E$, we recover
\eqref{inward}. Hence finite unions of inward minimizing sets are
inward minimizing. We shall also use
\begin{equation}\label{remove}
 P(G\setminus E;U)\le P(G;U)
 \quad\text{if }G\cap E\text{ is compactly supported in }U .
\end{equation}
This follows by applying \eqref{clip} to $G^c$ and taking
complements.

To prove \eqref{density}, let $X\in\spt\chi_E$ and put
$V(s)=|E\cap\mathbb B_s(X)|$ for $0<s<r$. By the coarea and gluing
formulas \cite[Theorems~18.1 and~16.16]{Maggi}, for almost every $s$
the sphere $\partial\mathbb B_s(X)$ carries no perimeter of $E$, and
the area of the trace of $E$ on this sphere equals $V'(s)$. For such
$s$ we compare $E$ with $E\setminus\mathbb B_s(X)$ in a slightly larger
ball. After cancellation outside the closed ball, \eqref{inward} gives
\[
 P(E;\mathbb B_s(X))\le V'(s),\qquad
 P(E\cap\mathbb B_s(X);\R^{n+1})\le 2V'(s).
\]
The first inequality and $V'(s)\le\HHm^n(\partial\mathbb B_s)$ give
the local perimeter bound $P(E;\mathbb B_s(X))\le C_ns^n$, which
extends to the exceptional radii by approximation. Applying the
Euclidean isoperimetric inequality \cite[Theorem~14.1]{Maggi} to the
second inequality, we obtain $2V'(s)\ge c_n V(s)^{\frac n{n+1}}$.
Since $X$ is a support point, $V(s)>0$ for all $s>0$, and integrating
$(V^{\frac1{n+1}})'\ge c_n$ gives \eqref{density}.

To prove stability, suppose that the sets $E_j$ are inward minimizing,
that $E_j\to E$ locally in $L^1$, and that $G\subset E$ agrees with $E$
outside a compact set $K\subset U$. By the local perimeter bound and
lower semicontinuity, $E$ has locally finite perimeter. Choose
$f\in C_c^\infty(U)$ with $0\le f\le1$ and $f=1$ in a neighborhood
of $K$. For almost every $t\in(0,1)$, the set $\{f>t\}$ has smooth
boundary, and none of the perimeter measures of $E$, $G$ or $E_j$
charges $\{f=t\}$. On such level surfaces the interior and exterior
traces of each characteristic function coincide almost everywhere.
Write $\operatorname{Tr}$ for this common trace. By coarea
\cite[Theorem~18.1]{Maggi}, for almost every $t$ these traces agree
with the Lebesgue representatives on $\{f=t\}$, and
\[
 \int_0^1 \int_{\{f=t\}}
 |\operatorname{Tr}\chi_{E_j}-\operatorname{Tr}\chi_E|\,d\HHm^n\,dt
 =\int_U|\chi_{E_j}-\chi_E|\,|Df|\,dX \longrightarrow 0 .
\]
After passing to a subsequence, the inner integral tends to zero
for almost every $t$. Fix one such level with the preceding properties
and put $V=\{f>t\}$, so that $K\Subset V\Subset U$.

Replace $E_j$ by $G$ inside $V$ and apply \eqref{clip} to the resulting
set and $E_j$ in $U$. The gluing formula
\cite[Theorem~16.16]{Maggi} cancels the perimeter contributions outside
$\overline V$. Since $G=E$ near $\partial V$, the interface term on the
right is the discrepancy between the traces of $E$ and $E_j$. Dropping
the nonnegative interface term on the left gives
\[
 P(G\cup E_j;V)\le P(G;V)
        +\int_{\partial V}
           |\operatorname{Tr}\chi_{E_j}-\operatorname{Tr}\chi_E|\,d\HHm^n .
\]
Since $G\cup E_j\to G\cup E=E$ locally in $L^1$, lower semicontinuity
of perimeter \cite[Proposition~12.15]{Maggi} gives $P(E;V)\le P(G;V)$,
and hence \eqref{inward} in $U$. The same proof applies if each $E_j$
is only inward minimizing in an open set $U_j$, where the sets $U_j$
exhaust the ambient space.
\end{proof}

\subsection{Contact with an inward minimizing set}\label{regularcontact}
We next show that contact with an inward minimizing obstacle
propagates along each connected component of the regular part of the
boundary of a locally perimeter minimizing set. Let $E\subset \mathcal C$ be subsets of $\HH$, where $E$ is
inward minimizing and $\mathcal C$ is locally perimeter minimizing. We claim
that on every connected component of the regular part of $\partial \mathcal C$,
the set of points belonging to $\spt\chi_E$ is relatively open and
closed. It is clearly relatively closed, so it suffices to prove that
it is relatively open.

Near a regular point, write $\mathcal C$ as $\{(y,t):t<f(y)\}$ in suitable
orthonormal coordinates $(y,t)$, where $f$ is a smooth solution of the
minimal surface equation. We work in a small closed cylinder whose
bottom $\{t=t_0\}$ lies below the graph of $f$. Let $\omega(y)$ be the
maximum of $t_0$ and of all $t$ such that $(y,t)$ belongs to the
cylinder and to $\spt\chi_E$. On a smaller base ball, $\omega$ is upper
semicontinuous and $\omega\le f$. We first show that no smooth function
$\psi$ with $\diver(\frac{D\psi}{\sqrt{1+|D\psi|^2}})<0$ can touch
$\omega$ from above at a point where $\omega>t_0$; we call such a
function a \emph{forbidden upper test function}. Suppose that such a function $\psi$ touches $\omega$ from above
at $y_0$. Adding a small multiple of $|y-y_0|^4$, we may assume that
the contact is strict. We lower the graph of $\psi$ slightly and delete
from $E$ the part lying above it in the cylinder. Since the contact is
strict, this modification is compactly supported, and it has positive
volume because the contact point $(y_0,\omega(y_0))$ belongs to
$\spt\chi_E$. For almost every small lowering, the cutting surface
carries no perimeter of $E$, and the traces of $E$ on its two sides
agree \cite[Theorems~16.16 and~18.1]{Maggi}. Write $A$ for the removed
set, $T$ for the part of the cut lying in the measure-theoretic
interior of $E$, and $S$ for the part of the reduced boundary of $E$
above the cut. The field $N=\frac{(-D\psi,1)}{\sqrt{1+|D\psi|^2}}$ has
positive divergence on $A$, and $-N$ is the outer unit normal of $A$
along $T$. The Gauss--Green formula \cite[Theorem~15.9]{Maggi} gives
\[
 0<\int_A\diver N
   =\int_S N\cdot\nu_E\,d\HHm^n-\HHm^n(T)
   \le\HHm^n(S)-\HHm^n(T).
\]
There is no contribution from the sides of the cylinder, since the
strict contact keeps the modification away from them. Hence removing
$A$ decreases the perimeter of $E$, which contradicts \eqref{inward}.

The points of $\spt\chi_E$ on the graph of $f$ over the base ball
correspond to the closed contact set $\{\omega=f\}$, and it remains to
show that this set is relatively open. Suppose that it has a relative
boundary point. Then we can choose a small ball $B_R(y_0)$, contained
in the complement of the contact set, whose boundary touches the
contact set at a point $y_1$ in the interior of the coordinate patch.
In the annulus $\frac R2\le|y-y_0|\le R$ consider
\[
 f(y)-\tau\big(e^{-k|y-y_0|^2}-e^{-kR^2}\big).
\]
For large fixed $k$ and small $\tau>0$, this function is a strict
supersolution of the minimal surface equation. Indeed, write the
linearization of the minimal surface operator at $f$ as
$a^{ij}\partial_{ij}+b^i\partial_i$, with $(a^{ij})$ uniformly
positive definite and all coefficients bounded. With $\xi=y-y_0$, this
operator applied to $e^{-k|\xi|^2}$ gives
\[
 e^{-k|\xi|^2}\big(4k^2a^{ij}\xi_i\xi_j
                    -2k\,\textstyle\sum_i a^{ii}-2k b^i\xi_i\big)>0
\]
for large $k$ on the closed annulus, and the assertion follows from
Taylor's formula, since the perturbation enters with a negative sign.
For small $\tau$, this function lies above $\omega$ on the inner
sphere, by compactness and upper semicontinuity, and it equals
$f\ge\omega$ on the outer sphere. If it dropped below $\omega$
somewhere in the annulus, then adding a constant to it would produce a
forbidden upper test function at an interior point. Hence it lies above
$\omega$ on the annulus, and also just outside the outer sphere, where
it exceeds $f$. Since it touches $\omega$ at $y_1$, it is again a
forbidden upper test function, a contradiction. All test functions can
be kept above the bottom of the cylinder by shrinking the patch and
$\tau$. This proves the claim. For an inward minimizing obstacle
contained in $\mathcal C^c$, the same argument applies with $\mathcal C^c$ in place of
$\mathcal C$.

\section{A subharmonic function on each graph}\label{distance}

Naff and Zhu \cite[Section~6.3, Theorem~23]{NZ} used a conformal change
of metric and a weighted distance comparison to study intersection
properties of minimal hypersurfaces. In the Euclidean upper half-space,
the relevant conformal metric is the hyperbolic one. Here we consider,
on one minimal graph, the hyperbolic distance to the subgraph of
another. The angle between the normal of the graph and the joining
geodesic enters the trace of the second variation, and we compose the
distance with a suitable increasing function to control this term. The
resulting subharmonicity is with respect to the induced Euclidean
metric, while the hyperbolic distance is invariant under the
simultaneous dilations of Section~\ref{sec:common}. In distance
calculations we always use the closed support of a subgraph, whereas
in perimeter and volume comparisons disjointness is understood up to
null sets. In particular, the supports of two disjoint limit sets may
intersect.

\begin{samepage}
\begin{lem}\label{lem:hypdist}
Let $\Sigma_i$ and $\Sigma_j$ be reduced positive graphs with heights
$u_i$ and $u_j$ over disjoint domains $D_i$ and $D_j$. Equip
$\HH=\R^n\times(0,\infty)$ with the hyperbolic metric
$g=z^{-2}(dx^2+dz^2)$, and let $d_j$ be the distance in this metric
to the closed subgraph $E_j=\{(x,z)\in\HH:0<z\le u_j(x)\}$,
where $u_j$ is extended by zero. Put
\[
 \psi(t)=\int_0^t e^{-2s}(\sinh s)^{\frac1n-1}\,ds .
\]
Then for every $\delta>0$ the function
\[
 h=z\big(\psi(\delta)-\psi(d_j)\big)_+
\]
is weakly subharmonic on $\Sigma_i$ with respect to its induced
Euclidean metric, that is, $\Delta_{\Sigma_i}h\ge0$ in the sense of
distributions on $\Sigma_i$, and it extends continuously by zero to
$\partial D_i\times\{0\}$. Moreover, for every nonnegative
$\phi\in C_c^\infty(\R^{n+1})$, whose support may meet
$\partial D_i\times\{0\}$, we have
$\int_{\Sigma_i}h\,\Delta_{\Sigma_i}\phi\,dA\ge0$ and
$\int_{\Sigma_i}h^2\,\Delta_{\Sigma_i}\phi\,dA\ge0$.
\end{lem}
\end{samepage}

\begin{proof}
\emph{Step~1: the weighted operator $L_M$.} We first work in the
hyperbolic metric. Write $Z=\nabla_g\log z$, and
let $M$ be a Euclidean minimal hypersurface in $\HH$. The trace of the
hyperbolic second fundamental form of $M$, regarded as a normal vector,
is $nZ^\perp$. Indeed, the Koszul formula for $g=z^{-2}g_{\mathrm{Euc}}$
shows that the Levi-Civita connection of $g$ is obtained from the
Euclidean one by adding $-X(\log z)Y-Y(\log z)X+\langle X,Y\rangle_g Z$;
taking normal components and tracing over a $g$-orthonormal tangent
frame gives the claim, since $M$ is Euclidean minimal. We use the
operator
\[
 L_M w=\Delta_{g|M}w+n\langle Z,\nabla_{g|M} w\rangle_g ,
\]
where $\Delta_{g|M}$ and $\nabla_{g|M}$ are taken with respect to the
metric induced by $g$. Writing $\Delta_M$ and $\nabla_M$ for the
Euclidean Laplacian and gradient on $M$, the conformal transformation
law for the Laplacian gives
$\Delta_{g|M}w=z^2\Delta_M w-(n-2)z\langle\nabla_M z,\nabla_M w\rangle$,
while the drift term equals $nz\langle\nabla_M z,\nabla_M w\rangle$.
Since $\Delta_M z=0$, we obtain
\begin{equation}\label{eq:hyp-transform}
 L_M w=z^2\Delta_M w+2z\langle\nabla_M z,\nabla_M w\rangle
       =z\Delta_M(zw).
\end{equation}

\emph{Step~2: a minimizing segment.} Fix $P\in\Sigma_i$. The
distance $d=d_j(P)$ is positive, since $E_j$ is
closed in $\HH$ and $P\notin E_j$, the base domains being disjoint.
Since closed bounded subsets of hyperbolic space are compact, a nearest
point $Q\in E_j$ exists; it lies on $\Sigma_j$, which is smooth at
every positive height. Let $V$ and $v$ be the initial and final unit
tangent vectors of the minimizing geodesic from $Q$ to $P$; by the
first variation formula, $V$ is normal to $\Sigma_j$. Set
\[
 A=\langle Z(P),v\rangle_g,\qquad B=\langle Z(Q),V\rangle_g,
 \qquad \kappa=|\langle v,N_i(P)\rangle_g|,
\]
where $N_i$ denotes a unit normal of $\Sigma_i$ with respect to $g$.
Along the geodesic, parametrized by arclength $s$ from $Q$, the
component $a$ of $Z$ in the direction of motion satisfies $a'=a^2-1$,
since $\nabla_g^2\log z=d\log z\otimes d\log z-g$. Solving with
$a(0)=B$ gives
\[
 a(s)=\frac{B\cosh s-\sinh s}{\cosh s-B\sinh s}.
\]
The denominator is at least $e^{-s}$, so this formula also covers the
cases $B=\pm1$. Substituting $A=a(d)$, we obtain
\begin{equation}\label{eq:hyp-ab}
 (\coth d+A)(\coth d-B)=\frac1{\sinh^2 d}.
\end{equation}

\emph{Step~3: a smooth upper barrier for $d_j$.} We identify the
tangent spaces at the two endpoints by parallel translation along the
geodesic. Choose $g$-orthonormal bases $e_k$ of
$T_P\Sigma_i$ and $f_k$ of $T_Q\Sigma_j=V^\perp$ such that $e_k=f_k$
for $k<n$ and $\langle e_n,f_n\rangle_g=\kappa$; this is possible by taking
$e_1,\dots,e_{n-1}$ in the intersection of the two tangent spaces and
choosing the sign of $f_n$. For $\lambda>0$, define a smooth map $q$
from a neighborhood of $P$ in $\Sigma_i$ to $\Sigma_j$ by sending the
point with normal coordinates $y$ with respect to the first basis to
the point with normal coordinates $\lambda y$ with respect to the
second basis; here normal coordinates are taken for the metrics induced
by $g$ on the two hypersurfaces. The smooth function
\[
 \tilde d(X)=\operatorname{dist}_g(X,q(X))
\]
satisfies $\tilde d\ge d_j$ near $P$ and $\tilde d(P)=d$.

\emph{Step~4: computation of $L_{\Sigma_i}\tilde d$.} For tangent
vectors $e$ at $P$ and $f$ at $Q$, let $e^\perp$ and
$f^\perp$ denote their components orthogonal to the joining geodesic.
The Hessian of the distance function on $\HH\times\HH$ at $(P,Q)$,
evaluated twice on the vector $(e,f)$, is
\[
 \coth d\,(|e^\perp|^2+|f^\perp|^2)
 -\frac{2\langle e^\perp,f^\perp\rangle_g}{\sinh d}.
\]
To see this, move the endpoints along ambient geodesics with initial
velocities $e$ and $f$, and join them by constant-speed geodesics
parametrized on $[0,d]$. By the first variation formula
\cite[Theorem~6.3]{LeeRiemannian}, the first derivative of the distance
is $\langle e,v\rangle_g-\langle f,V\rangle_g$. In the second
derivative the endpoint accelerations vanish, and differentiating the
unit tangent vectors projects the derivative of the variation field
onto the orthogonal complement of the joining geodesic. Thus only the
perpendicular Jacobi field $J$ contributes. Since the sectional
curvature equals $-1$, in a parallel orthonormal frame $J$ satisfies
$J''-J=0$ \cite[Chapter~10]{LeeRiemannian}, whence
\[
 J(s)=\frac{\sinh(d-s)f^\perp+\sinh s\,e^\perp}{\sinh d}.
\]
The second derivative is therefore
\[
 \langle J'(d),e^\perp\rangle_g-\langle J'(0),f^\perp\rangle_g
 =\int_0^d(|J'|^2+|J|^2)\,ds ,
\]
and substituting $J$ gives the claimed formula for the Hessian. The
gradients of the distance with respect to $P$ and $Q$ are $v$ and $-V$.
Since the differential of $q$ takes values in $T\Sigma_j$, which at $Q$
is orthogonal to $V$, it follows that
$|\nabla_{g|\Sigma_i}\tilde d|^2=1-\kappa^2$ at $P$. For the trace we have
\[
 \sum_k|e_k^\perp|^2=n-1+\kappa^2,\qquad
 \sum_k\langle e_k^\perp,f_k\rangle_g=n-1+\kappa .
\]
The image under $q$ of the coordinate ray of $\Sigma_i$ in the
direction $e_k$ has initial velocity $\lambda f_k$. The coordinate rays
at both endpoints are intrinsic geodesics, so their ambient
accelerations are given by the corresponding second fundamental forms.
After summation over $k$, these accelerations contribute
$n\langle Z(P)^\perp,v\rangle_g-n\lambda^2 B$, by the formula for the
mean curvature vector proved above. The drift term in $L_{\Sigma_i}$
supplies the tangential part $n\langle Z(P)^\top,v\rangle_g$.
Consequently, at $P$,
\[
 L_{\Sigma_i}\tilde d=(n-1+\kappa^2+n\lambda^2)\coth d
       -\frac{2\lambda(n-1+\kappa)}{\sinh d}+n(A-\lambda^2 B).
\]
Since $\coth d-B>0$, the right-hand side is minimized at
$\lambda=\frac{n-1+\kappa}{n(\cosh d-B\sinh d)}$, where the sum of the
terms involving $\lambda$ equals
\[
 -\frac{(n-1+\kappa)^2}{n\sinh^2d\,(\coth d-B)}
 =-\frac{(n-1+\kappa)^2}{n}(\coth d+A)
\]
by \eqref{eq:hyp-ab}. Collecting the coefficients of $\coth d$ and
$A$, we obtain
\begin{align*}
 L_{\Sigma_i}\tilde d
 &=\Big(1-\frac1n\Big)(1-\kappa)^2\coth d
     +\Big(2(1-\kappa)-\frac{(1-\kappa)^2}{n}\Big) A\\
 &\le (1-\kappa^2)\Big[\Big(1-\frac1n\Big)\coth d+2\Big].
\end{align*}
Here we used $|A|\le1$, $0\le2(1-\kappa)-\frac{(1-\kappa)^2}{n}\le2(1-\kappa)$, and
$(1-\kappa)^2\le1-\kappa\le1-\kappa^2$, which hold since $0\le \kappa\le1$. Since
$\frac{\psi''(d)}{\psi'(d)}=-2-(1-\frac1n)\coth d$, the chain rule gives
\[
 L_{\Sigma_i}\psi(\tilde d)
 =\psi'(d)L_{\Sigma_i}\tilde d+\psi''(d)(1-\kappa^2)\le0
 \quad\text{at }P.
\]

\emph{Step~5: subharmonicity of $h$.} If $d<\delta$, the function
$z(\psi(\delta)-\psi(\tilde d))$ touches $h$
from below at $P$, since $\psi$ is increasing and $\tilde d\ge d_j$,
and by \eqref{eq:hyp-transform} it has nonnegative Euclidean Laplacian
at $P$. If $d\ge\delta$, the zero function is such a lower support. If
a smooth function touches $h$ from above at $P$, then it also touches
this lower support from above at $P$, and therefore its Laplacian at
$P$ is nonnegative. Thus $\Delta_{\Sigma_i}h\ge0$ in the viscosity
sense. In local coordinates, the Laplacian of the induced metric has the
form $a^{kl}\partial_{kl}+b^k\partial_k$, with smooth coefficients, a
positive definite matrix $(a^{kl})$ and no zeroth-order term. It thus
belongs to the class treated in \cite[Section~9]{HL}, which consists of
operators with smooth variable coefficients, first-order terms, a
positive definite principal part and a nonpositive zeroth-order
coefficient. Hence the linear equivalence of Harvey and Lawson
\cite[Corollary~9.4]{HL} gives $\Delta_{\Sigma_i}h\ge0$ in the sense of
distributions; since $h$ is continuous, one may also use the earlier
result of Ishii \cite{Ishii}. As $\Delta_{\Sigma_i}$ is symmetric with
respect to the area measure, which has a smooth positive density in
local coordinates, this means that
$\int_{\Sigma_i}h\,\Delta_{\Sigma_i}\phi\,dA\ge0$ for every nonnegative
$\phi\in C_c^\infty(\Sigma_i)$.

\emph{Step~6: behavior near $\partial D_i\times\{0\}$.} Finally,
$0\le h\le z\psi(\delta)$, since the integral defining $\psi$
converges and $\psi\ge0$. In fact, $\psi'(t)$ is of order
$t^{\frac1n-1}$ as $t\downarrow0$ and decays exponentially as
$t\to\infty$, so that $\psi(\infty)<\infty$. In particular, $h$ extends
continuously by zero to $\partial D_i\times\{0\}$. For $\epsilon>0$,
the functions $(h-\epsilon)_+$ and $(h-\epsilon)_+^2$ vanish near
$\partial D_i\times\{0\}$ and are weakly subharmonic. Indeed, for a
smooth convex nondecreasing function $F$ and $\phi\ge0$, testing the
weak inequality with $F'(h)\phi$ gives
\[
 -\int_{\Sigma_i}\langle\nabla F(h),\nabla\phi\rangle\,dA
 \ge\int_{\Sigma_i} F''(h)|\nabla h|^2\phi\,dA\ge0 .
\]
This test is admissible: $h$ is locally Lipschitz, since $d_j$ is
positive on $\Sigma_i$, so compactly supported Lipschitz test
functions are justified by smoothing in local charts. Approximating the
convex functions $(t-\epsilon)_+$ and $(t-\epsilon)_+^2$ by convolution
and passing to the limit in distributions proves the assertion. Since
$u_i$ has continuous zero boundary values, on every compact subset of
$\R^{n+1}$ the positivity sets of these two functions stay in a compact
part of $\Sigma_i$. We may therefore test their distributional
inequalities with any nonnegative $\phi\in C_c^\infty(\R^{n+1})$.
Letting $\epsilon\downarrow0$ and using \eqref{area}, we obtain
$\int_{\Sigma_i} h\,\Delta_{\Sigma_i}\phi\,dA\ge0$ and
$\int_{\Sigma_i} h^2\,\Delta_{\Sigma_i}\phi\,dA\ge0$ for every
such $\phi$. Here we used that, by minimality, $\Delta_{\Sigma_i}\phi$
is the tangential trace of the ambient Hessian of $\phi$ and is
therefore bounded on the support of $\phi$.
\end{proof}
\section{A common scale for the three pairs}\label{sec:common}

We need a point at a definite height at which the distance to the
other subgraph is nearly minimal. The following estimate is uniform as
$\delta$ decreases to the infimum of this distance, even when that
infimum is zero.

\begin{lem}\label{thick}
Let $0<K,L<\infty$, and let $h$ be the function of
Lemma~\ref{lem:hypdist} with $0<\delta\le L$. Suppose that, for some
$R>0$,
\[
 0<\int_{\Sigma_i\cap\mathbb B_R}h^2\,dA,\qquad
 \int_{\Sigma_i\cap\mathbb B_{4R}}h^2\,dA
 \le K\int_{\Sigma_i\cap\mathbb B_R}h^2\,dA .
\]
Then there is a point of $\Sigma_i\cap\mathbb B_{2R}$ at which $h>0$
and $z\ge cR$, where $c>0$ depends only on $n$, $K$ and $L$.
\end{lem}

\begin{proof}
\emph{Step~1: normalization.} Suppose that the lemma fails. Then
there is a sequence of
configurations as in the statement, with fixed $n$, $K$ and $L$, such
that every point of $\Sigma_i\cap\mathbb B_{2R}$ at which $h>0$
satisfies $z<\epsilon R$, where $\epsilon=\epsilon_m\to0$. The graphs,
$\delta$ and $R$ may vary along the sequence. We dilate by $\frac1R$
and multiply $h$ by a positive constant to arrange
\[
 \int_{\mathbb B_1} h^2\,dA=1,\qquad
 \int_{\mathbb B_4}h^2\,dA\le K,\qquad
 \{h>0\}\cap\mathbb B_2\subset\{z\le\epsilon\},
 \qquad\epsilon\longrightarrow0 .
\]
These normalizations preserve weak subharmonicity, and the new function
is still positive precisely where $d_j<\delta$. In this proof $\Sigma$
denotes the first graph, and integrals over ambient sets are taken over
their intersections with $\Sigma$, unless otherwise specified.

\emph{Step~2: energy estimates.} For $\tau>0$, the truncation
$h_\tau=(h-\tau)_+$ is locally Lipschitz
and weakly subharmonic, and on compact sets it vanishes near the
boundary of $\Sigma$, as shown in the proof of Lemma~\ref{lem:hypdist}.
For a smooth cutoff function $\eta$ supported in $\mathbb B_4$, testing
with $h_\tau\eta^2$ and using the Cauchy--Schwarz inequality gives
\[
 \int\eta^2|\nabla_\Sigma h_\tau|^2
 \le -2\int \eta h_\tau\langle\nabla_\Sigma h_\tau,\nabla_\Sigma\eta\rangle
 \le 2\Big(\int\eta^2|\nabla_\Sigma h_\tau|^2
       \int h_\tau^2|\nabla_\Sigma\eta|^2\Big)^{\frac12}.
\]
Since $\nabla_\Sigma h=0$ almost everywhere on $\{h=0\}$, letting
$\tau\downarrow0$ gives $\int\eta^2|\nabla_\Sigma h|^2
\le4\int h^2|\nabla_\Sigma\eta|^2$. Choosing $\eta=1$ on $\mathbb B_2$,
we see that the Dirichlet integral of $h$ over $\mathbb B_2$ is at most
$CK$.

Next, let $\eta$ be supported in $\mathbb B_2$ and equal to one on
$\mathbb B_{\frac32}$. Testing the equation $\Delta_\Sigma z=0$ with
$z(h_\tau\eta)^2$, expanding the derivative and using the
Cauchy--Schwarz inequality, we obtain
\begin{align*}
 \int(h_\tau\eta)^2|\nabla_\Sigma z|^2
 &=-2\int z h_\tau\eta
      \langle\nabla_\Sigma z,\nabla_\Sigma(h_\tau\eta)\rangle\\
 &\le 4\int z^2|\nabla_\Sigma(h_\tau\eta)|^2 .
\end{align*}
On the support of the integrand on the right-hand side we have
$z\le\epsilon$, so the preceding Dirichlet bound and the $L^2$ bound
show that the right-hand side is at most $CK\epsilon^2$, independently
of $\tau$. Letting $\tau\downarrow0$ and using $z^2|\nabla_\Sigma h|^2
\le\epsilon^2|\nabla_\Sigma h|^2$ almost everywhere in $\mathbb B_2$,
we obtain
\begin{equation}\label{small}
 \int_{\mathbb B_{\frac32}}
 \left(h^2|\nabla_\Sigma z|^2+z^2|\nabla_\Sigma h|^2\right)dA
 \le C K\epsilon^2 .
\end{equation}

\emph{Step~3: choice of a box.} Partition $\HH$ into boxes $Q=(x_Q+[-\frac s2,\frac s2)^n)\times[s,2s)$,
where $s$ ranges over the integer powers of $2$ and, for each $s$, the
centers $x_Q$ range over the lattice $s\mathbb Z^n$. Fix
$M>10(1+\sqrt n)e^{2L}$. For a box $Q$ meeting
$\Sigma\cap\mathbb B_1\cap\{h>0\}$, put
\[
 Q^*=B_{2Ms}(x_Q)\times(\frac s4,4s).
\]
Such a box has $s\le\epsilon$, so these enlarged boxes lie in
$\mathbb B_{\frac32}$ for all sufficiently small $\epsilon$. An enlarged
box contains points at height $z$ only if $\frac z4<s<4z$, and for each
of these at most four scales the centers form a lattice of spacing $s$.
Hence the enlarged boxes have bounded overlap, depending only on $M$
and $n$. Writing $m_Q=\int_Q h^2\,dA$, we claim that there is a box $Q$
with $m_Q>0$ such that
\[
 \int_{Q^*}h^2\,dA\le C m_Q,\qquad
 \int_{Q^*}\left(h^2|\nabla_\Sigma z|^2+
 z^2|\nabla_\Sigma h|^2\right)dA\le C\epsilon^2 m_Q.
\]
Indeed, add the two left-hand sides, the second one multiplied by
$\epsilon^{-2}$, and sum over all boxes under consideration. By bounded
overlap and \eqref{small}, this sum is bounded by a constant depending
only on $n$, $K$ and $L$. Since
$\sum_Q m_Q\ge\int_{\mathbb B_1}h^2\,dA=1$, some box with $m_Q>0$ has
its combined expression bounded by that constant times $m_Q$.

\emph{Step~4: rescaling.} Translate $x_Q$ to the origin, divide all
coordinates by $s$, and
multiply the transformed function by $(\frac{s^n}{m_Q})^{\frac12}$;
denote the result by $w$, and continue to write $\Sigma$ for the
transformed graph. In $V=B_{2M}\times(\frac14,4)$ we have
\begin{equation}\label{box}
 \int_V w^2\,dA\le C,\qquad
 \int_V\left(w^2|\nabla_\Sigma z|^2+|\nabla_\Sigma w|^2\right)dA=o(1).
\end{equation}
Indeed, area is multiplied by $s^{-n}$, and differentiation in the new
variables contributes a factor $s$. Thus the new Dirichlet integral
equals $\frac{s^2}{m_Q}\int_{Q^*}|\nabla_\Sigma h|^2\,dA$, and
$s^2\le16z^2$ on $Q^*$ in the old coordinates. The factor
$|\nabla_\Sigma z|$ is invariant under dilations. Moreover, the closed
box $[-\frac12,\frac12]^n\times[1,2]$ carries mass $\int w^2\,dA$ at
least one.

\emph{Step~5: a uniform bound.} We next obtain a uniform bound for
$w$ on $V'=B_M\times(\frac12,3)$
from the mean value inequality on minimal submanifolds. Following
\cite[Lemma~2]{LiWang}, we give the local argument for our weakly
subharmonic function. Fix $P\in\Sigma\cap V'$, put $\rho=|X-P|$, and
let $F(r)=\int_{\Sigma\cap\mathbb B_r(P)}w^2\,dA$. For $0<r<\frac18$,
the closed ball $\overline{\mathbb B}_r(P)$ lies in $V$ and stays at
positive height. Its intersection with $\Sigma$ is compact, since a
limit point of $\Sigma$ lying over the boundary of the base domain
would have height zero. Thus $(r^2-\rho^2)_+$ has compact support on
$\Sigma$. Using a nonnegative partition of unity and mollification in
coordinate charts, we approximate this function in $W^{1,2}(\Sigma)$
by nonnegative smooth functions supported in a fixed compact subset of
$\Sigma\cap V$. Since $w^2$ is locally Lipschitz, we may pass to the
limit in the weak inequality $\Delta_\Sigma w^2\ge0$ and obtain
$\int_{\rho<r}\langle\nabla_\Sigma w^2,\nabla_\Sigma\rho^2\rangle\,dA\ge0$.
Since $\Delta_\Sigma\rho^2=2n$, the divergence theorem on regular
sublevel sets and the coarea formula on $\Sigma$
\cite[Theorem~18.8]{Maggi} give, for almost every $r$,
\[
 2n F(r)\le 2r\int_{\rho=r}w^2|\nabla_\Sigma\rho|\,d\HHm^{n-1}
          \le 2r F'(r).
\]
Here we used $|\nabla_\Sigma\rho|\le1$ and the fact that the critical
set of $\rho^2$ on $\Sigma$ has zero area: at a density point of this
set the differential of $\nabla_\Sigma\rho^2$ would vanish,
contradicting $\Delta_\Sigma\rho^2=2n$. For the same reason, the coarea
formula shows that $F$ is absolutely continuous on compact subsets of
$(0,\frac18)$. It follows that $r^{-n}F(r)$ is nondecreasing, and since
$\Sigma$ is smoothly embedded, its limit as $r\downarrow0$ is
$|B_1|w(P)^2$. Taking $r=\frac1{16}$ and using \eqref{box}, we obtain
$|B_1|w(P)^2\le 16^n F(\frac1{16})\le C$, uniformly in $P$ and along
the sequence.

\emph{Step~6: the limit measure.} After passing to a subsequence,
the measures $w^2\,dA$ on $V'$
converge weakly-$*$ to a Radon measure $\mu$ on $V'$. For every
horizontal coordinate $x_k$ and every $\phi\in C_c^1(V')$, minimality
and integration by parts give
\[
 \int w^2\partial_k\phi\,dA
 =-2\int \phi w\langle\nabla_\Sigma w,\nabla_\Sigma x_k\rangle\,dA
   +\int w^2\nu_k\langle D\phi,\nu\rangle\,dA ,
\]
where $\nu$ is the upward Euclidean unit normal of $\Sigma$. Here we
decomposed $D\phi$ into its tangential and normal parts and used
$\Delta_\Sigma x_k=0$. By the Cauchy--Schwarz inequality and
\eqref{box}, both terms on the right-hand side tend to zero, since
$\sum_{k=1}^n\nu_k^2=1-\nu_z^2=|\nabla_\Sigma z|^2$. Thus all
horizontal derivatives of $\mu$ vanish. Consequently
$\mu=dx\otimes\sigma$ on the product cylinder $V'$ for a nonnegative
Radon measure $\sigma$ on $(\frac12,3)$. Indeed, for a fixed test function
$\vartheta\in C_c^\infty((\frac12,3))$, the distribution
$\varphi\mapsto\int\varphi(x)\vartheta(z)\,d\mu$ on the connected ball
$B_M$ has zero gradient, hence is a constant multiple of Lebesgue
measure, and the constant depends linearly on $\vartheta$ and is
nonnegative for $\vartheta\ge0$. The closed unit box $[-\frac12,\frac12]^n\times[1,2]$ is
compactly contained in $V'$, so its $\mu$-measure is at least the upper
limit of its $w^2\,dA$-measures. Since its horizontal cross section has
volume one, $\sigma([1,2])\ge1$.

Choose a smooth function $\zeta$ with $0\le\zeta\le1$, compact support
in $(\frac12,3)$, and $\zeta=1$ on $[1,2]$. Indexing the sequence by
$m$, let $p_m$ be the density with respect to $dx$ of the projection of
$\zeta w^2\nu_z\,dA$ to $B_M$, extended by zero outside the
corresponding base domain. Since the projection is injective on
$\Sigma$ and $\nu_z\,dA=dx$, the preceding estimate shows that the
functions $p_m$ are uniformly bounded in $L^\infty(B_M)$. For
$\varphi\in C_c(B_M)$,
\[
 \left|\int_{B_M}\varphi p_m\,dx-\int_{V'}\varphi\zeta w^2\,dA\right|
 \le \|\varphi\|_\infty\int_{V'}w^2|\nabla_\Sigma z|^2\,dA=o(1),
\]
where we used $1-\nu_z\le1-\nu_z^2$. The product form of $\mu$ and the
density of $C_c(B_M)$ in $L^1(B_M)$ now give
\[
 p_m\rightharpoonup^* \int\zeta\,d\sigma>0
 \quad\text{in }L^\infty(B_M).
\]

\emph{Step~7: conclusion.} Since the closed unit box has positive
mass, it contains a point at
which $w>0$. By the definition of $h$, this point has hyperbolic
distance less than $\delta\le L$ to the second closed subgraph. Since
translations in the base and dilations are hyperbolic isometries, it
follows that, in the present coordinates, the second closed subgraph
meets
\[
 B_{\frac M2}\times[e^{-L},2e^L].
\]
Indeed, along a joining geodesic segment of hyperbolic length at most
$L$, the derivative of $\log z$ with respect to hyperbolic arclength has
absolute value at most one, so $e^{-L}\le z\le 2e^L$ along the segment.
Its Euclidean speed is $z$, so its endpoint has horizontal component of
norm at most $\frac{\sqrt n}{2}+2Le^L<\frac M2$, by the choice of $M$.
A ball of Euclidean radius $\frac{e^{-L}}4$ about this endpoint lies in
the larger cylinder below. After passing to a further subsequence, the
rescaled open subgraphs $F_m$ of the second graphs converge locally in
$L^1(\HH)$ to a set $F$, by the local perimeter bound in the proof of
Lemma~\ref{lattice} and the compactness theorem
\cite[Corollary~12.27]{Maggi}. The convergence holds in $L^1$ on the
fixed cylinder
\[
 B_{\frac{3M}4}\times\left(\frac12e^{-L},3e^L\right),
\]
which contains the preceding ball for every $m$. Hence
\eqref{density} gives a uniform positive lower bound for the volumes of
the sets $F_m$ in this cylinder, and the limit $F$ has positive volume
there.

We integrate over this cylinder, regarding $p_m$ as a function of $x$
alone. Since the two base domains are disjoint,
\begin{align*}
 0=\int p_m\chi_{F_m}\,dx\,dz
 &=\int p_m(\chi_{F_m}-\chi_F)\,dx\,dz+\int p_m\chi_F\,dx\,dz\\
 &\longrightarrow \left(\int\zeta\,d\sigma\right)
                   \int\chi_F\,dx\,dz>0 .
\end{align*}
Indeed, the absolute value of the first term on the right-hand side is
at most $\|p_m\|_\infty\|\chi_{F_m}-\chi_F\|_1$, which tends to zero.
For the second term, we use Fubini's theorem and test the weak-$*$
convergence of $p_m$ against the function
$x\mapsto\int_{\frac12e^{-L}}^{3e^L}\chi_F(x,z)\,dz$, which is
integrable on $B_{\frac{3M}4}$ and is extended by zero to $B_M$. This
contradiction proves the lemma.
\end{proof}

\begin{pro}\label{common}
Let $\Sigma_1,\Sigma_2,\Sigma_3$ be reduced positive graphs over
pairwise disjoint domains. There are dilations $X\mapsto X/R_k$ with
$R_k\to\infty$ along which the subgraphs of the three graphs converge
locally in $L^1(\HH)$ to three nonempty, pairwise disjoint inward
minimizing subgraphs, and the closed subgraphs of the three graphs
converge locally in the Hausdorff sense to the supports of the
corresponding limits. For every pair, the hyperbolic distance between
the supports of the limits equals the hyperbolic distance between the
closed subgraphs of the original graphs, and it is attained.
\end{pro}

\begin{proof}
Let $E_1,E_2,E_3$ be the closed subgraphs of $\Sigma_1,\Sigma_2,\Sigma_3$,
as in Lemma~\ref{lem:hypdist}. Fix a positive integer $k$. For each
pair $i<j$ put $b_{ij}=\operatorname{dist}_g(E_i,E_j)$, and let
$h_{ij}$ be the function of Lemma~\ref{lem:hypdist} on $\Sigma_i$ with
$\delta=b_{ij}+\frac1k$. Then $h_{ij}$ does not vanish identically.
Indeed, choose a hyperbolic geodesic segment of length less than
$b_{ij}+\frac1k$ joining $E_i$ to $E_j$; its last point in $E_i$
belongs to $\Sigma_i$ and has distance less than $b_{ij}+\frac1k$ from
$E_j$. Put
\[
 I_{ij}(R)=\int_{\Sigma_i\cap\mathbb B_R} h_{ij}^2\,dA .
\]
For each fixed $k$, these three functions of $R$ are nondecreasing,
positive for large $R$, and bounded by $CR^{n+2}$, by \eqref{area} and
$h_{ij}\le z\psi(\infty)$. Fix $K>4^{3(n+2)}$. We claim that there are
arbitrarily large $R$ such that $I_{ij}(4R)\le KI_{ij}(R)$ for all three
pairs. Otherwise there is $R_0$ such that all three integrals are
positive at $R_0$ and, for every $R\ge R_0$, at least one of the ratios
$I_{ij}(4R)/I_{ij}(R)$ exceeds $K$, while the others are at least one.
Iterating, we would obtain
\[
 K^m\prod_{i<j} I_{ij}(R_0)
 \le\prod_{i<j} I_{ij}(4^mR_0)
 \le C(4^mR_0)^{3(n+2)},
\]
which is impossible for large $m$. The threshold $R_0$ may depend on
$k$, but $K$ does not.

Choose such an $R_k\ge k$ and divide all coordinates by $R_k$. With
$L=1+\max_{i<j}b_{ij}$, Lemma~\ref{thick} yields, for each pair $i<j$,
a point of the dilated graph $\Sigma_i$ in the fixed compact region
$\overline{\mathbb B}_2\cap\{z\ge c\}$ at hyperbolic distance less than
$b_{ij}+\frac1k$ from the dilated set $E_j$. For each pair, choose a
nearest point of the dilated set $E_j$. Since the closed hyperbolic
$L$-neighborhood of this compact region is compact, we can pass to a
single subsequence along which all six points converge in $\HH$. By
the local perimeter bounds in Lemma~\ref{lattice} and the compactness
theorem \cite[Corollary~12.27]{Maggi}, after a further common
extraction the three dilated subgraphs converge locally in $L^1(\HH)$.
Moreover, the dilated closed subgraphs, which are the supports of the
dilated subgraphs, converge locally in the Hausdorff sense to the
supports of the limits. Indeed, let $X_m\to X\in\HH$, where $X_m$ lies
in the support of the $m$-th set of the sequence. For every
sufficiently small $r>0$, the ball $\mathbb B_r(X)$ eventually contains
$\mathbb B_{r/2}(X_m)$, so \eqref{density} and the local $L^1$
convergence show that the limit has positive volume in
$\mathbb B_r(X)$; thus $X$ belongs to the support of the limit.
Conversely, every ball about a point of the support of the limit has
positive limiting volume and therefore meets the supports of all sets
with sufficiently large index. In particular, each limit is nonempty,
since the chosen points converge to points of the supports of the
limits. Approximating arbitrary points of the supports of the $i$-th
and the $j$-th limit, and using that dilations are hyperbolic
isometries, we see that their distance is at least $b_{ij}$; the limits
of the chosen pairs of points show that equality holds and that the
distance is attained. By Lemma~\ref{lattice}, the limits are inward
minimizing. Products of characteristic functions converge locally in
$L^1$, so the limits are pairwise disjoint up to null sets. Finally,
the distributional inequality $\partial_z\chi\le0$ for the
characteristic function $\chi$ of each dilated subgraph passes to the
limit. Testing it with products of nonnegative functions of $x$ and of
$z$, and then using a countable dense family of test functions of $z$,
we see that for almost every $x$ the vertical section of the limit has
nonpositive distributional derivative. Such a section has a
nonincreasing representative, so it agrees almost everywhere with an
interval starting at zero, possibly empty or unbounded. Hence each
limit is a subgraph.
\end{proof}

\section{Pairs attaining their distance}\label{contact}

To each of the limit subgraphs we shall associate a nonempty inward
minimizing vertical cylinder in $\R^{n+1}$, whose base is contained, up
to a null set, in the projection of that subgraph.

\subsection{Positive distance}
For smooth hypersurfaces, Naff and Zhu
\cite[Theorem~23 and Proposition~25]{NZ} prove a weighted distance
inequality and analyze its equality case. The operator below is their
drift Laplacian for the weight function $-n\log z$. The limiting
supports may be singular. We first prove the inequality for closed
subgraphs with smooth upper boundary and pass to the limit. We then
derive rigidity in the open region between the two supports.

\begin{lem}\label{lem:posdist}
Equip $\HH=\R^n\times(0,\infty)$ with the hyperbolic metric
$g=z^{-2}(dx^2+dz^2)$. Let $E_1,E_2\subset\HH$ be nonempty closed sets,
each of which is a local Hausdorff limit of closed subgraphs of
reduced positive graphs. Write
$d_i=\operatorname{dist}_g(\,\cdot\,,E_i)$. Then $d_1+d_2$ is
superharmonic on $\HH\setminus(E_1\cup E_2)$, in the sense of
distributions, for the operator
\[
 L=\Delta_g+n\langle\nabla_g\log z,\nabla_g\,\cdot\,\rangle_g
   =z^2\Delta+z\partial_z .
\]
Suppose moreover that $\delta=\operatorname{dist}_g(E_1,E_2)>0$ is
attained. Then there exist a unit vector $e\in\R^n$, a number $b\in\R$
and numbers $a_1\le0\le a_2$ with
$\operatorname{arsinh}a_2-\operatorname{arsinh}a_1=\delta$ such that
\[
 \{x\cdot e-b=a_i z\}\cap\HH\subset\partial E_i\quad(i=1,2),
\]
and the component of $\HH\setminus(E_1\cup E_2)$ containing the
interior of a minimizing segment, that is, of a geodesic segment of
length $\delta$ joining $E_1$ to $E_2$, is precisely
$\{a_1z<x\cdot e-b<a_2z\}$.
\end{lem}

\begin{proof}
\emph{Step~1: the smooth case.} Put $t=\log z$ and $Z=\nabla_g t$.
We first consider the distance to the closed subgraph of a single
reduced positive graph; its upper boundary $M$ is a smooth Euclidean
minimal hypersurface in $\HH$. Let $P$ lie outside this closed
subgraph, and let $Q\in M$ be a nearest point. Let $V$ and $v$ be the
initial and final unit tangent vectors of the minimizing geodesic from
$Q$ to $P$, whose length we denote by $s$, and put
$A=\langle Z(P),v\rangle_g$ and $B=\langle Z(Q),V\rangle_g$. By
\eqref{eq:hyp-ab}, applied to this segment,
$(\coth s+A)(\coth s-B)=\frac1{\sinh^2s}$.

For $\lambda>0$, define a map $q$ from a neighborhood of $P$ in $\HH$
into $M$ as follows: take normal coordinates of $\HH$ at $P$, project
orthogonally onto $v^\perp$, translate parallel along the geodesic to
$V^\perp=T_QM$, multiply by $\lambda$, and apply the intrinsic
exponential map of $M$ at $Q$. Then
$\tilde d(X)=\operatorname{dist}_g(X,q(X))$ is a smooth upper support
function at $P$ for the distance to the subgraph, and at $P$ we have
\[
 L\tilde d=n\left(\coth s+A+\lambda^2(\coth s-B)
                         -\frac{2\lambda}{\sinh s}\right).
\]
Indeed, the radial direction $v$ contributes zero to the Hessian. For
each of the $n$ directions orthogonal to $v$, the perpendicular Jacobi
field has coefficient $\frac{\lambda\sinh(s-r)+\sinh r}{\sinh s}$ in a
parallel frame, where $r$ denotes arclength from $Q$, and its index
form equals $(1+\lambda^2)\coth s-\frac{2\lambda}{\sinh s}$. The
endpoint accelerations contribute $-n\lambda^2 B$ to the trace, since
the hyperbolic mean curvature vector of $M$ is $nZ^\perp$ by Euclidean
minimality, and the drift term contributes $nA$. Choosing
$\lambda=(\cosh s-B\sinh s)^{-1}$ and using \eqref{eq:hyp-ab}, we
obtain $L\tilde d=0$ at $P$.

Any smooth function touching the distance from below at $P$ also
touches $\tilde d$ from below at $P$, so its $L$-value at $P$ is
nonpositive. The operator $L=z^2\Delta+z\partial_z$ has smooth variable
coefficients on $\HH$, the positive definite principal part
$z^2\Delta$, the first-order term $z\partial_z$ and no zeroth-order
term; on balls with compact closure in $\HH$, where $z$ is bounded away
from zero, it is uniformly elliptic. It therefore belongs to the class
treated in \cite[Section~9]{HL}, and the linear equivalence of Harvey
and Lawson \cite[Corollary~9.4]{HL} (see also \cite{Ishii}), applied
to the negative of the distance, gives $L$-superharmonicity in the
sense of distributions, the formal adjoint of $L$ being taken with
respect to $dx\,dz$.

\emph{Step~2: passage to the limit.} To pass to the limit, fix a
compact set in $\HH$ and a point of the
nonempty limit set. Approximating that point gives a uniform upper
bound on the compact set for the distances to the approximating sets,
so all nearest points lie in a fixed compact set. Every limit of
nearest points belongs to the limit set, and every nearest point in the
limit set can be approximated by points of the approximating sets.
These two facts give pointwise convergence of the distance functions,
which is locally uniform by the common Lipschitz bound. Moreover, every
compact subset of the complement of the limit set eventually misses the
approximating sets. Testing there and passing to the limit gives
$Ld_i\le0$, and hence $L(d_1+d_2)\le0$, on $\HH\setminus(E_1\cup E_2)$.

\emph{Step~3: a strong minimum principle.} Now suppose that
$\delta>0$ is attained, and let $\Omega$ be the
component in the statement. By the triangle inequality,
$d_1+d_2\ge\delta$ on $\Omega$, with equality on the interior of the
minimizing segment. To prove the strong minimum principle, we
lift a function $f(x,z)$ to $\widetilde f(x,y)=f(x,|y|)$,
$y\in\R^2\setminus\{0\}$. In polar coordinates,
\[
 \Delta_{x,y}\widetilde f
 =\Delta_x f+\partial_{zz} f+\frac1z\partial_z f
 =z^{-2}Lf,\qquad z=|y|.
\]
To justify this identity in the sense of distributions for continuous
$f$, take a smooth test function $\phi$ with compact support in the
lifted domain and set
\[
 \bar\phi(x,z)=\frac1{2\pi}\int_0^{2\pi}
      \phi(x,z\cos\theta,z\sin\theta)\,d\theta .
\]
The angular second derivative integrates to zero, so polar integration
in $y$ and the formal adjoint of $L$ with respect to $dx\,dz$ give
\begin{align*}
 \langle\Delta_{x,y}\widetilde f,\phi\rangle
 &=2\pi\int_\Omega f\left(z\Delta_x\bar\phi+
                   z\partial_{zz}\bar\phi+\partial_z\bar\phi\right)dx\,dz\\
 &=2\pi\left\langle Lf,\frac{\bar\phi}{z}\right\rangle ,
\end{align*}
since $\partial_{zz}(z\bar\phi)-\partial_z\bar\phi
=z\partial_{zz}\bar\phi+\partial_z\bar\phi$. If $\phi\ge0$, then
$\frac{\bar\phi}{z}$ is a nonnegative test function on $\Omega$. Hence
the lift of $d_1+d_2$ is superharmonic in the sense of distributions.

Mollifying on balls with compact closure in the lifted domain and using
local uniform convergence, we see that this continuous lift satisfies
the mean value inequality for superharmonic functions. At an interior
minimum, the average over every sufficiently small ball must equal the
minimum, so the lift is constant on that ball. The lifted domain is
homeomorphic to $\Omega\times\mathbb S^1$ and hence connected, so
$d_1+d_2=\delta$ on $\Omega$. Since $Ld_1$ and $Ld_2$ are nonpositive
distributions whose sum vanishes, both vanish. Hence the lifts of $d_1$
and $d_2$ are harmonic in the sense of distributions, and therefore
smooth by Weyl's lemma. In particular, $d=d_1$ is smooth on $\Omega$.

\emph{Step~4: rigidity.} Since $d$ is $1$-Lipschitz and decreases
with unit speed along a
minimizing segment to $E_1$, we have $|\nabla_g d|=1$. Put
$p=\langle Z,\nabla_g d\rangle_g$. The Bochner formula for drift
Laplacians \cite[Remark~24, (20)]{NZ}, with weight function $-n\log z$,
reads
\begin{align*}
 \frac12 L|\nabla_g d|^2
 &=|\nabla_g^2d|^2+\langle\nabla_g d,\nabla_g Ld\rangle_g\\
 &\quad+(\operatorname{Ric}_g-n\nabla_g^2t)(\nabla_g d,\nabla_g d).
\end{align*}
Indeed, differentiating the drift term in $Ld$ adds
$n\nabla_g^2t(\nabla_g d,\nabla_g d)$ to the gradient term, which
accounts for the minus sign. Since $|\nabla_gd|=1$, $Ld=0$,
$\operatorname{Ric}_g=-ng$ and $\nabla_g^2t=dt\otimes dt-g$, we obtain
\[
 |\nabla_g^2d|^2=np^2,\qquad \Delta_g d=-np .
\]
Differentiating $|\nabla_g d|^2=1$ shows that the Hessian of $d$
vanishes in the direction of $\nabla_gd$. Its restriction to the
$n$-dimensional orthogonal complement therefore has squared norm
$\frac1n(\Delta_gd)^2$, so by the equality case of the Cauchy--Schwarz
inequality all its eigenvalues equal $-p$. Consequently
\[
 \nabla_X\nabla_g d=-p(X-\langle X,\nabla_g d\rangle_g\nabla_g d).
\]
Differentiating $p$ and using the Hessian of $t$, we obtain
\begin{align*}
 X(p)&=p\,X(t)-X(d)-p\big(X(t)-pX(d)\big)\\
     &=-(1-p^2)X(d).
\end{align*}

If $|p|=1$ at some point, then integrating the last identity along
paths and using the uniqueness of solutions of ordinary differential
equations, we find that $p\equiv1$ or $p\equiv-1$ on $\Omega$, and hence
$d=\pm t+\text{constant}$. Otherwise $|p|<1$ on $\Omega$, and
$\operatorname{arctanh}p+d=d_0$ is constant. In this case
$w=\sinh(d-d_0)$ satisfies $Z(w)=p\cosh(d-d_0)=-w$ and
\[
 \nabla_g^2 w(X,Y)= w\,X(d)Y(d)
     +\cosh(d-d_0)\nabla_g^2d(X,Y)=w\,g(X,Y).
\]
Since $Z=z\partial_z$, the first identity gives $w=\frac{\ell(x)}z$
locally. For horizontal indices $\alpha,\beta$, the second identity
gives
\[
 \frac{w}{z^2}\delta_{\alpha\beta}
 =\partial_{\alpha\beta}w-\frac{\delta_{\alpha\beta}}z\partial_z w
 =\frac{\partial_{\alpha\beta}\ell}z+\frac{w}{z^2}\delta_{\alpha\beta}.
\]
Thus $D_x^2\ell=0$. Moreover, $1+w^2=|\nabla_g w|^2=|D_x\ell|^2+w^2$,
so $|D_x\ell|=1$. On overlapping coordinate balls, the two affine
functions representing $zw$ coincide on the projection of the overlap,
which is open, so their coefficients agree. Since $\Omega$ is
connected, we obtain a single expression
\[
 d=d_0+\operatorname{arsinh}\frac{x\cdot e-b}{z}
 \qquad (|e|=1).
\]

\emph{Step~5: identification of $\Omega$.} In either case, let $d_*$
be the function on $\HH$ given by the
resulting formula. The set $\{0<d_*<\delta\}$ is either a horizontal
slab or the intersection of $\HH$ with two open half-spaces; in
particular, it is connected. Since $d_1=d_*$ on $\Omega$, the set
$\Omega$ is contained in $\{0<d_*<\delta\}$, and it is open and
relatively closed in this set. Indeed, at any point of
$\{0<d_*<\delta\}$ in the closure of $\Omega$ we have $d_1=d_*>0$ and
$d_2=\delta-d_*>0$ by continuity, so the point lies in
$\HH\setminus(E_1\cup E_2)$ and hence in $\Omega$. Therefore
$\Omega=\{0<d_*<\delta\}$, and the two boundary sheets of this set lie
in $\partial E_1$ and $\partial E_2$, respectively. Both $E_1$ and
$E_2$ are downward closed on each vertical line, that is,
$(x,z)\in E_i$ implies $(x,z')\in E_i$ for $0<z'<z$, since this
property passes to local Hausdorff limits. In the first case, the upper
horizontal sheet would therefore meet the open slab after a small
downward translation; this excludes the case $d=\pm t+\text{constant}$.
In the remaining case, put $a_1=\sinh(-d_0)$ and $a_2=\sinh(\delta-d_0)$,
so that the two sheets are $\{x\cdot e-b=a_iz\}\cap\HH$, $i=1,2$. If
$a_1>0$, decreasing $z$ slightly at a point of the first sheet
increases $\frac{x\cdot e-b}{z}$ into the interval $(a_1,a_2)$. If
$a_2<0$, the same motion on the second sheet decreases this ratio into
$(a_1,a_2)$. Both contradict downward closure. Hence $a_1\le0\le a_2$,
as claimed.
\end{proof}

\subsection{Minimizing separators}
We recall the local form of the maximum principle for nested
minimizing boundaries. Suppose that $\mathcal A\subset \mathcal C$ and that both sets are
locally perimeter minimizing in an open set $U$. If
$P\in\partial \mathcal A\cap\partial \mathcal C\cap U$, then, in some ball about $P$,
\begin{equation}\label{nested}
 \mathcal A=\mathcal C\quad\text{up to a null set}.
\end{equation}
To see this, take the representatives of density one, so that the
inclusion holds pointwise and, by \cite[Theorem~21.11]{Maggi}, both
boundaries are the supports of the corresponding perimeter measures.
In every ball compactly contained in $U$, both sets minimize perimeter
under arbitrary compactly supported modifications. Zuniga's
local maximum principle \cite[Definition~2.5 and Theorem~3.1]{Zuniga},
applied with the constant weight $a\equiv1$, gives
$\partial \mathcal A=\partial \mathcal C$ near $P$, even if $P$ is a singular point.
For the constant weight, this is the nested maximum principle of
Sternberg, Williams and Ziemer \cite[Theorem~2.2]{SWZ}; its connection
with Simon's strict maximum principle \cite[Corollary~1]{Simon} is
explained in \cite[Section~3.3]{Zuniga}.

On the common regular part, the outer normals of $\mathcal A$ and $\mathcal C$ agree
because $\mathcal A\subset \mathcal C$, and by \cite[Theorems~15.9 and~28.1]{Maggi} the
singular sets carry no perimeter. Hence $D(\chi_{\mathcal A}-\chi_{\mathcal C})=0$ in a
smaller ball, so $\chi_{\mathcal A}-\chi_{\mathcal C}$ is almost everywhere constant there. A
nonzero constant would exclude $P$ from both perimeter supports. This
proves \eqref{nested}.

\begin{lem}\label{sep}
Let $U=\HH$ or $U=\R^{n+1}$, and let $E_1,\dots,E_k$ be pairwise
disjoint inward minimizing sets in $U$. Then there are pairwise
disjoint locally perimeter minimizing sets $\mathcal C_1,\dots,\mathcal C_k$ in $U$ with
$E_i\subset \mathcal C_i$ for every $i$. If $U=\R^{n+1}$, then at most two of the
sets $E_i$ are nonempty.
\end{lem}

\begin{proof}
Fix open sets $V\Subset W\Subset U$. For each $i$, minimize $P(F;W)$
subject to
\[
 E_i\subset F\subset U\setminus\bigcup_{j\ne i}E_j,
 \qquad F=E_i\quad\text{off }V,
\]
and among the minimizers let $F_i$ be one of least volume in $V$. The
admissible class contains $E_i$, and the obstacle conditions and the
exterior values are preserved under local $L^1$ convergence. Hence
compactness and lower semicontinuity of perimeter
\cite[Corollary~12.27 and Proposition~12.15]{Maggi} give a minimizer,
and a second application, to a sequence of minimizers whose volumes in
$V$ decrease to the infimum, gives a minimizer of least volume, since
$\overline V\subset W$.

Let $G$ be any set agreeing with $F_i$ outside a compact subset of $V$.
Then $E_i\setminus G$ and $G\cap\bigcup_{j\ne i}E_j$ are contained in
that compact subset, and $(G\cup E_i)\setminus\bigcup_{j\ne i}E_j$ is
admissible. Hence
\[
 P(F_i;W)
 \le P\Big((G\cup E_i)\setminus\bigcup_{j\ne i}E_j;W\Big)
 \le P(G;W)
\]
by \eqref{clip}, \eqref{remove}, and Lemma~\ref{lattice} applied to the
finite union $\bigcup_{j\ne i}E_j$. Thus $F_i$ minimizes perimeter in
$V$ without constraints. For $i\ne j$, the differences
$F_i\setminus F_j$ and $F_j\setminus F_i$ are admissible for the
problems defining $F_i$ and $F_j$, respectively. The inequality
\[
 P(F_i\setminus F_j;W)+P(F_j\setminus F_i;W)
 \le P(F_i;W)+P(F_j;W)
\]
follows from the inequality for unions and intersections
\cite[Lemma~12.22]{Maggi} applied to $F_i$ and $F_j^c$. By minimality,
each term on the left-hand side is at least the corresponding term on
the right-hand side, so the differences are minimizers as well. An
overlap $F_i\cap F_j$ of positive volume would lie in $V$, and removing
it would strictly decrease the volumes in $V$, a contradiction.
Finally, we exhaust $U$ by such sets $V$ and pass to a common diagonal
subsequence, using \cite[Theorems~21.11 and~21.14]{Maggi}, to obtain
locally perimeter minimizing sets $\mathcal C_i$ in $U$. Local $L^1$ convergence
preserves all inclusions and the pairwise disjointness.

For the second assertion, let $U=\R^{n+1}$ and suppose that three of
the sets, say $E_1,E_2,E_3$, are nonempty. Since $\mathcal C_1,\mathcal C_2,\mathcal C_3$ are
nonempty and pairwise disjoint, each of them has nonempty boundary. Fix
a boundary point of each of them and take a simultaneous blow-down:
divide all three sets by radii $R_m\to\infty$ and pass to a common
subsequence converging locally in $L^1$. By \cite[Theorem~21.14]{Maggi},
the limits are still locally perimeter minimizing, and the rescaled
boundary points converge to the origin. For any fixed $r>0$, the ball
of radius $\frac r2$ about each rescaled boundary point eventually lies
in $\mathbb B_r$, and the two-sided density estimates
\cite[Theorem~21.11]{Maggi} for locally perimeter minimizing sets in $\R^{n+1}$
bound the volumes of both phases in this ball from below by
$c_nr^{n+1}$. Passing to the limit, we see that the origin lies in all
three perimeter supports. The first limit is contained in the
complement of the second, and both are locally perimeter minimizing,
so by \eqref{nested} they are complementary in a neighborhood of the
origin. This leaves no room there for the third limit, contrary to its
positive density at the origin.
\end{proof}

\subsection{Contact at zero distance}

\begin{lem}\label{zerocontact}
If two disjoint inward minimizing subgraphs in $\HH$ have a common
support point, then their supports contain a common vertical line
$\{x\}\times(0,\infty)$.
\end{lem}

\begin{proof}
Let $E_1,E_2$ be the two subgraphs and let $P\in\HH$ be a common
support point. By Lemma~\ref{sep}, there is a locally perimeter
minimizing set $\mathcal C_1$ in $\HH$ containing $E_1$ whose complement
$\mathcal C_2=\HH\setminus \mathcal C_1$ contains $E_2$. Write
$S=\partial \mathcal C_1=\partial \mathcal C_2$, the boundary being taken in $\HH$. Every
ball about $P$ meets $E_1\subset \mathcal C_1$ and $E_2\subset \mathcal C_2$ in positive
volume, so $P\in S$. We show that there is a connected component of the
regular part of $S$ along which both obstacles have contact; note that
$P$ itself may be singular.

\emph{Step~1: local obstacle problems.} Fix a ball
$B=\mathbb B_R(P)\Subset\HH$ and a slightly larger
concentric ball $W\Subset\HH$. For $i=1,2$, minimize perimeter in $W$
subject to
\[
 E_i\subset G_i\subset \mathcal C_i,\qquad G_i=E_i\quad\text{off } B,
\]
and choose a minimizer $G_i$ of least volume in $B$, as in the proof of
Lemma~\ref{sep}. To see that $G_i$ is locally perimeter minimizing in
$B$, take a competitor, first adjoin $E_i$ to it using \eqref{clip},
and then remove $\mathcal C_i^c$ using \eqref{remove}; the latter step is
permissible since $\mathcal C_i^c$ is locally perimeter minimizing and hence
inward minimizing. Every small ball about $P$ meets $E_i$ and $\mathcal C_i^c$
in positive volume, since the other obstacle lies in $\mathcal C_i^c$. As
$E_i\subset G_i\subset \mathcal C_i$, it follows that $P$ belongs to the
perimeter supports of both $G_i$ and $\mathcal C_i$. Applying \eqref{nested} to
the locally perimeter minimizing sets $G_i\subset \mathcal C_i$ for $i=1,2$, we find that
$G_i=\mathcal C_i$ almost everywhere in a common neighborhood of $P$.

Choose a connected component $M$ of the regular part of $S\cap B$ that
meets this common neighborhood; such a component exists by the density
of the regular part \cite[Theorem~26.5]{Maggi}. For each $i$, the set
$M\cap\spt|D\chi_{G_i}|$ is nonempty and relatively closed in $M$, and
it is relatively open by \eqref{nested}, since $M\subset\partial \mathcal C_i$.
By connectedness, $G_i=\mathcal C_i$ near every point of $M$.

\emph{Step~2: a regular point on $\partial B$.} We claim that
$\overline M\cap\partial B$ contains a regular point of $S$. The regular part of $S$ in $B$ is relatively open in $S$ and
locally connected, so its component $M$ is open in $S$; consequently,
$\overline M\setminus M$ is compact. Since $M$ is closed in the regular
part of $S$ in $B$, every regular point of $\overline M\setminus M$
lies on $\partial B$. If there were no such point, then
$\overline M\setminus M$ would be contained in the singular set of $S$,
which by \cite[Theorem~28.1]{Maggi} is empty for $n\le6$ and has
Hausdorff dimension at most $n-7$ for $n\ge7$. In either case we would
have $\HHm^{n-1}(\overline M\setminus M)=0$.

We show that under this assumption $M$ would be stationary across
$\overline M\setminus M$. Cover this compact set by finitely many balls
with centers $P_j\in\overline M\setminus M$ and radii $r_j$ such that
$\sum_j r_j^{n-1}$ is arbitrarily small. Given a smooth vector field,
multiply it by the product of cutoff functions that vanish on these
balls, are equal to one outside the concentric balls of twice the
radii, and have gradients bounded by $\frac{C}{r_j}$. The resulting
field has compact support in $M$, so the first variation of $M$
vanishes on it. By the local perimeter bound
\cite[Theorem~21.11]{Maggi}, the terms in which a derivative falls on a
cutoff function are bounded by
\[
 C\sum_j\frac{\HHm^n(S\cap\mathbb B_{2r_j}(P_j))}{r_j}
 \le C'\sum_j r_j^{n-1},
\]
while the area of the part of $M$ on which the product of the cutoff
functions differs from one is at most $C\sum_j r_j^n$. Both errors tend
to zero. Hence the first variation of $M$ would vanish for every smooth
vector field, in particular for a field equal to $X-P$ near
$\overline M$, which gives $n\HHm^n(M)=0$, a contradiction.

\emph{Step~3: propagation of contact.} Let $Q$ be such a regular
point on $\partial B$. We claim that $Q$
belongs to the support of each $E_i$. Otherwise, for some $i$, a
neighborhood of $Q$ is disjoint from $\spt\chi_{E_i}$. Let
$\nu=\frac{Q-P}{R}$ and set $\Pi=\{X:(X-P)\cdot\nu<R-\eta\}$. For
$\eta>0$ sufficiently small and then $R'>R$ sufficiently close to $R$,
the cap $\overline{\mathbb B}_{R'}(P)\setminus\Pi$ lies in this
neighborhood and $W'=\mathbb B_{R'}(P)\Subset W$. Since $G_i=E_i$ on
$W'\setminus\overline B$, the set $G_i\cap\Pi^c\cap W'$ is contained in
$\overline B$ and is disjoint from $E_i$. Since the half-space $\Pi^c$
is perimeter minimizing, being calibrated by its constant outer normal,
\eqref{remove} gives
\[
 P(G_i\cap\Pi;W')\le P(G_i;W').
\]
Consider the set that equals $G_i\cap\Pi$ in $W'$ and $G_i$ outside
$W'$. The modification is supported in $\overline B\Subset W'$, so this
set agrees with $G_i$ near $\partial W'$, and the gluing creates no
perimeter there. It contains $E_i$, is contained in $\mathcal C_i$, and agrees
with $E_i$ outside $B$. Adding the unchanged perimeter outside $W'$, we
obtain the same comparison in $W$, so this set is also a minimizer.
Since $G_i$ has least volume in $B$, the removed part
$G_i\cap\Pi^c\cap W'$ has zero volume. However, $Q\in\overline M$, the
cap contains a neighborhood of $Q$, and at points of $M$ in this
neighborhood we have $G_i=\mathcal C_i$ locally, where $\mathcal C_i$ has positive
density. This contradiction proves the claim. Applying the contact
argument of Section~\ref{regularcontact} to $E_i\subset \mathcal C_i$ for
$i=1,2$, we conclude that both obstacles have contact along the entire
connected component $\Gamma$ of the regular part of $S$ containing $Q$.

\emph{Step~4: vertical lines.} We next show that the vertical
direction is tangent to $\Gamma$
everywhere. Otherwise, near some point of $\Gamma$, the set $S$ is a
graph $z=f(x)>0$ over a ball $B'\subset\R^n$, and one of the two
obstacles is confined, up to a null set, to the region above this
graph. Take a cylinder $B'\times(a,b)$ with $0<a<f<b$ on $B'$. For
almost every $x\in B'$, the vertical section of this obstacle meets
$(a,f(x))$ only in a null set. Since this section is an interval
starting at zero, it is then empty in $(f(x),b)$ as well, which
contradicts contact in the cylinder. Thus the vertical vector field is
tangent to $\Gamma$, and its local integral curves through points of
$\Gamma$ stay in $\Gamma$. The projection of $\Gamma$ to the base has
constant rank $n-1$, so by the rank theorem \cite[Theorem~4.12]{Lee},
the image of a sufficiently small open subset of $\Gamma$ contains a
smooth $(n-1)$-dimensional submanifold. The projection of the singular
set of $S$ has zero $\HHm^{n-1}$ measure by \cite[Theorem~28.1]{Maggi},
since orthogonal projection is $1$-Lipschitz. Choose $x$ in this
submanifold outside the projection of the singular set. The set
\[
 \{t>0:(x,t)\in\Gamma\}
\]
is nonempty and, by the integral curve property, open. It is also
closed in $(0,\infty)$: a limit point at positive height lies in $S$,
since $S$ is closed in $\HH$; it is a regular point by the choice of
$x$; and it belongs to $\Gamma$, since connected components of the
regular part are closed in the regular part. Hence the whole vertical
line $\{x\}\times(0,\infty)$ lies in $\Gamma$, and thus in the supports
of both obstacles.
\end{proof}

\subsection{Cylinders in the whole space}

\begin{pro}\label{cyl}
Let $E_1,E_2$ be two disjoint nonempty inward minimizing subgraphs in
$\HH$ whose closed supports are local Hausdorff limits of closed
subgraphs of reduced positive graphs. Suppose that the hyperbolic
distance between the two supports is attained. Then for each $i=1,2$
there is a measurable set $A_i\subset\R^n$ of positive measure,
contained up to a null set in the projection of $E_i$, such that
$A_i\times\R$ is inward minimizing in $\R^{n+1}$.
\end{pro}

\begin{proof}
Write $E_i=\{(x,z):0<z<v_i(x)\}$ up to a null set. First suppose that
the support of $E_i$ contains a vertical line $\{x_0\}\times(0,\infty)$,
and take $A_i=\{v_i=\infty\}$. As $T\to\infty$, the translated sets
$E_i-Te_{n+1}$ converge to $A_i\times\R$ locally in $L^1(\R^{n+1})$, by
monotone convergence on each vertical line. We must verify that $A_i$
has positive measure, since the line was obtained only in the closed
support. By \eqref{density} applied at $(x_0,T)$, for every $T>1$,
\[
 |(E_i-Te_{n+1})\cap\mathbb B_1((x_0,0))|
 =|E_i\cap\mathbb B_1((x_0,T))|\ge c_n.
\]
Passing to the limit, we obtain the same lower bound for $A_i\times\R$,
so $|A_i|>0$. The cylinder $A_i\times\R$ is inward minimizing by
Lemma~\ref{lattice}, since $E_i-Te_{n+1}$ is inward minimizing in the
half-space $\{z>-T\}$ and these half-spaces exhaust $\R^{n+1}$.

If the attained distance is zero, the two supports meet, and
Lemma~\ref{zerocontact} provides a common vertical line in both
supports, so the first case applies to both sets. If the distance is
positive, Lemma~\ref{lem:posdist} shows that each support contains the
intersection of a hyperplane with $\HH$. If this hyperplane is
vertical, it contains a vertical line, and the first case applies.
Otherwise its intersection with $\HH$ has the form $\{z=\ell(x)\}$ over
$\{\ell>0\}$ for a nonconstant affine function $\ell$. We claim that
$v_i\ge\ell$ almost everywhere on the half-space $\{\ell>0\}$. Indeed,
let $t>0$ be rational and let $x$ be a density point of
$\{v_i<t<\ell\}$. For every sufficiently small $r>0$, all points of
$\mathbb B_r((x,\ell(x)))$ have height larger than $t$, so the
intersection of this ball with $E_i$ lies over
$B_r(x)\setminus\{v_i<t<\ell\}$. Hence its volume is at most
$2r|B_r(x)\setminus\{v_i<t<\ell\}|=o(r^{n+1})$, contrary to
\eqref{density}, since $(x,\ell(x))$ belongs to the support of $E_i$.
Thus each set $\{v_i<t<\ell\}$ is a null set, and the union of these
sets over all rational $t>0$ is $\{v_i<\ell\}$. Taking
$A_i=\{\ell>0\}$, we obtain a half-space $A_i\times\R$, which is
perimeter minimizing by calibration with its constant normal. This
proves the proposition.
\end{proof}

\section{Proofs of the main results}\label{sec:cor}

\begin{proof}[Proof of Theorem~\ref{thm:main}\,(1)]
Suppose that $D$ has at least three nonzero components, and select
three of them. Each selected component $D'$ is a proper subset of
$\R^n$ and satisfies $\partial D'\subset\partial D$, since it is
relatively closed in $D$. Hence Lemma~\ref{lem:reduction} applies to
the restriction of $u$ to each of them, with the sign and the regular
value chosen separately, and yields three reduced positive graphs over
pairwise disjoint domains. Proposition~\ref{common} gives three
pairwise disjoint nonempty inward minimizing limit subgraphs
$E_1,E_2,E_3$ whose closed supports are local Hausdorff limits of
closed subgraphs of reduced positive graphs, and such that every pair
attains its distance. Applying Proposition~\ref{cyl} first to $E_1,E_2$
and then to $E_1,E_3$, and retaining one set $A_i$ for each index, we
obtain three inward minimizing cylinders $A_i\times\R$ in $\R^{n+1}$
with $|A_i|>0$, where each $A_i$ is contained, up to a null set, in the
projection of $E_i$. Writing the limit heights as $v_i$, Fubini's
theorem gives, for $i\ne j$ and every $R>0$,
\[
 0=|(E_i\cap E_j)\cap(B_R\times(0,1))|
   =\int_{B_R}\min\{1,v_i,v_j\}\,dx .
\]
Thus the projections $\{v_i>0\}$, and consequently the three cylinders,
are pairwise disjoint up to null sets. This contradicts
Lemma~\ref{sep}.

The bound is attained by the classical construction based on the
horizontal catenoid. Spruck \cite[Example~1.8]{Spruck} describes one of
the two graph pieces, and Benedetti and Nelli
\cite[Figure~3]{BenedettiNelli} illustrate the two disjoint graphs.
Consider the horizontal catenoid $x_2^2+x_3^2=\cosh^2 x_1$ in $\R^3$.
Fix $a>1$ and put $r=\sqrt{\cosh^2x_1-x_2^2}$ and $u=r-a$ on the set
where $|x_2|<\cosh x_1$. Direct differentiation gives
\[
 Du=\frac{1}{r}(\cosh x_1\sinh x_1,-x_2),\qquad
 \sqrt{1+|Du|^2}=\frac{\cosh^2 x_1}{r}.
\]
Hence
\[
 \diver\left(\frac{Du}{\sqrt{1+|Du|^2}}\right)
 =\partial_1(\tanh x_1)-\partial_2\left(\frac{x_2}{\cosh^2x_1}\right)=0.
\]
The set where $u>0$ is $\{\cosh^2x_1-x_2^2>a^2\}$, which consists of
the two open sets
\[
 \left\{\pm x_1>\operatorname{arcosh}a,\quad
   |x_2|<\sqrt{\cosh^2 x_1-a^2}\right\}.
\]
Each of them is connected, since for fixed $x_1$ its section is an
interval in the $x_2$-direction centered at $(x_1,0)$, and these
centers form a ray. On each of the two sets, $u$ is the height of a
vertically translated part of the catenoid, and it extends continuously
by zero to the boundary. Thus $u$ solves \eqref{eq:mse} on the union of
the two sets, which has two nonzero components. Both graphs are
nonplanar, since $\partial_{22}u(x_1,0)=-\frac{1}{\cosh x_1}\ne0$ on
the two rays. For $n>2$, take the product of each domain with
$\R^{n-2}$ and extend the height independently of the additional
coordinates. The added components of the gradient vanish, so the
equation, the zero boundary values, and nonplanarity are preserved.
\end{proof}

\begin{proof}[Proof of Theorem~\ref{thm:main}\,(2)]
Let $D'$ be the nonzero component on which $u$ has sublinear growth
and suppose there is a second nonzero component. Apply
Lemma~\ref{lem:reduction} first to $u|_{D'}$ and then to $u$ on the
second component. This gives reduced positive graphs
$\Sigma_1,\Sigma_2$ with heights $u_1,u_2$ over disjoint domains.
The base of $\Sigma_1$ lies in $D'$ and $u_1<|u|$ there.
Let $E_1,E_2$ be their closed subgraphs, fix
$\delta>\operatorname{dist}_g(E_1,E_2)$, and let $h$ be the function on
$\Sigma_1$ given by Lemma~\ref{lem:hypdist}. Choose a geodesic segment
of length less than $\delta$ joining $E_1$ to $E_2$. Its last point in
$E_1$ lies on $\Sigma_1$ and has distance less than $\delta$ from
$E_2$, so $h$ is positive there. By \eqref{area} and
$h\le z\psi(\delta)$, for all sufficiently large $R$ we have
\[
 0<I(R)=\int_{\Sigma_1\cap\mathbb B_R} h^2\,dA\le C R^{n+2}.
\]
If $I(4R)>4^{n+3}I(R)$ held for every sufficiently large $R$,
then for a fixed such $R$ the iterates $I(4^jR)$ would grow at least as
fast as $4^{j(n+3)}I(R)$, contradicting the upper bound. Hence there are
$R_m\to\infty$ with $I(4R_m)\le4^{n+3}I(R_m)$. By Lemma~\ref{thick},
applied with $K=4^{n+3}$ and $L=\delta$, there are points
$(x_m,u_1(x_m))\in\Sigma_1$ such that
\[
 |x_m|\le2R_m,\qquad |u(x_m)|\ge u_1(x_m)\ge cR_m .
\]
Since the zero extension of $u_1$ is bounded on compact sets,
$|x_m|\to\infty$. All $x_m$ belong to $D'$, and
$\frac{|u(x_m)|}{|x_m|}\ge\frac c2$ for all sufficiently large $m$.
This contradicts \eqref{eq:sublinear} on $D'$.

Thus a nonzero component of sublinear growth is the only nonzero
component. If $u$ has sublinear growth on all of $D$, this gives the
asserted bound whenever a nonzero component exists. If $D$ is also
nonempty and all its components are nonzero, then $D$ is connected.
The graph of $u$ is homeomorphic to $D$ by vertical projection.
\end{proof}

\begin{proof}[Proof of Corollary~\ref{cor:conj}]
Vertical projection identifies the components of $\Sigma$ with those
of $D$, and a nonplanar component of $\Sigma$ lies over a nonzero
component of $D$. The two bounds on the number of nonplanar components
therefore follow from Theorem~\ref{thm:main}.

Suppose now that $u$ has sublinear growth and that its graph over a
component $D'$ of $D$ is planar. Since $D'$ is open, the hyperplane
containing this graph is not vertical, so $u$ agrees on $D'$ with an
affine function. This function vanishes on $\partial D'\subset\partial D$,
which is nonempty because $D'$ is a nonempty open proper subset of
$\R^n$. If the affine function were nonconstant, its zero hyperplane
would contain $\partial D'$. Each of the two open half-spaces bounded
by this hyperplane is connected and disjoint from $\partial D'$, so each
of them is either contained in $D'$ or disjoint from it. At least one of
them meets $D'$, since $D'$ is nonempty and open, and is therefore
contained in $D'$. Along a ray in this half-space orthogonal to the
hyperplane, the absolute value of the affine function grows linearly,
which contradicts sublinear growth. Hence the affine function is
constant, and since it vanishes on $\partial D'\ne\emptyset$, we obtain
$u=0$ on $D'$. Finally, if $\Sigma$ has no planar components, then the
nonempty graph $\Sigma$ has exactly one component.
\end{proof}

\begin{proof}[Proof of Corollary~\ref{cor:sign}]
Consider the open set $D_0=\{x\in D:u(x)\ne0\}$. Every point of
$\partial D_0$ belongs either to $\partial D$ or to the zero set of $u$
in $D$, so $u$ vanishes on $\partial D_0$. Thus the restriction of $u$
to $D_0$ belongs to $C^2(D_0)\cap C^0(\overline{D_0})$, solves
\eqref{eq:mse} on $D_0$, and has sublinear growth. Every component of
$D_0$ is nonzero, so by Theorem~\ref{thm:main}\,(2) the set $D_0$ is
empty or connected. If $D_0$ is empty, then $u\equiv0$. Otherwise $u$
has a constant sign on the connected set $D_0$ by continuity, and $u=0$
on $D\setminus D_0$.
\end{proof}

\vskip12pt

\subsection*{Acknowledgments}
This work was partially supported by the National Natural Science
Foundation of China (Grant Nos.~12471050 and 12201138) and NSF of Henan Province (Grant No. 262300421869).

\medskip
\noindent\textbf{Declaration of AI use.}
ChatGPT (OpenAI) was used to develop and check mathematical arguments
and to assist with the preparation of this manuscript.


\vskip24pt

\begin{thebibliography}{99}

\bibitem{BenedettiNelli}
A. Benedetti and B. Nelli, \emph{On Meeks' conjecture on
disjoint minimal graphs}, preprint, 2026,
\href{https://arxiv.org/abs/2610.20508}{arXiv:2610.20508}.

\bibitem{GilbargTrudinger}
D. Gilbarg and N. S. Trudinger, \emph{\href{https://doi.org/10.1007/978-3-642-61798-0}{Elliptic Partial Differential
Equations of Second Order}}, Classics in Mathematics,
Springer-Verlag, Berlin, 2001.

\bibitem{HL}
F. R. Harvey and H. B. Lawson, Jr., \emph{\href{https://doi.org/10.1007/s00574-013-0028-4}{The equivalence of
viscosity and distributional subsolutions for convex subequations---a
strong Bellman principle}}, Bull. Braz. Math. Soc. (N.S.)
\textbf{44} (2013), no.~4, 621--652.

\bibitem{Ishii}
H. Ishii, \emph{On the equivalence of two notions of weak solutions,
viscosity solutions and distribution solutions}, Funkcial. Ekvac.
\textbf{38} (1995), no.~1, 101--120.

\bibitem{Lee}
J. M. Lee, \emph{\href{https://doi.org/10.1007/978-1-4419-9982-5}{Introduction to Smooth Manifolds}},
2nd ed., Grad. Texts in Math., vol.~218, Springer, New York, 2013.

\bibitem{LeeRiemannian}
J. M. Lee, \emph{\href{https://doi.org/10.1007/978-3-319-91755-9}{Introduction to Riemannian Manifolds}},
2nd ed., Grad. Texts in Math., vol.~176, Springer, Cham, 2018.

\bibitem{LiWang}
P. Li and J. Wang, \emph{\href{https://doi.org/10.4310/MRL.2001.v8.n6.a7}{Finiteness of disjoint minimal graphs}},
Math. Res. Lett. \textbf{8} (2001), no.~5--6, 771--777.

\bibitem{Maggi}
F. Maggi, \emph{\href{https://doi.org/10.1017/CBO9781139108133}{Sets of Finite Perimeter and Geometric Variational
Problems}}, Cambridge Stud. Adv. Math., vol.~135, Cambridge
University Press, Cambridge, 2012.

\bibitem{Meeks}
W. H. Meeks III, \emph{Global problems in classical minimal surface
theory}, in \emph{Global Theory of Minimal Surfaces}, Clay Math.
Proc., vol.~2, Amer. Math. Soc., Providence, RI, 2005, pp.~453--469.

\bibitem{MP}
W. H. Meeks III and J. P\'erez,
\emph{\href{https://doi.org/10.1090/S0273-0979-2011-01334-9}{The classical theory of minimal surfaces}},
Bull. Amer. Math. Soc. (N.S.) \textbf{48} (2011), no.~3, 325--407.

\bibitem{MeeksRosenberg}
W. H. Meeks III and H. Rosenberg, \emph{\href{https://doi.org/10.4007/annals.2005.161.727}{The uniqueness of the
helicoid}}, Ann. of Math. (2) \textbf{161} (2005), no.~2, 727--758.

\bibitem{NZ}
K. Naff and J. J. Zhu, \emph{\href{https://doi.org/10.1007/s12220-025-02006-3}{Half-space intersection properties for
minimal hypersurfaces}}, J. Geom. Anal. \textbf{35} (2025), Paper No.~172.
Theorem numbers refer to \href{https://arxiv.org/abs/2401.09669v2}{arXiv:2401.09669v2}.

\bibitem{Simon}
L. Simon, \emph{\href{https://doi.org/10.4310/jdg/1214441373}{A strict maximum principle for area minimizing
hypersurfaces}}, J. Differential Geom. \textbf{26} (1987), no.~2, 327--335.

\bibitem{Spruck}
J. Spruck, \emph{\href{https://doi.org/10.1017/S1474748002000178}{Two-dimensional minimal graphs over unbounded
domains}}, J. Inst. Math. Jussieu \textbf{1} (2002), no.~4, 631--640.

\bibitem{SWZ}
P. Sternberg, G. Williams and W. P. Ziemer, \emph{\href{https://doi.org/10.1515/crll.1992.430.35}{Existence,
uniqueness, and regularity for functions of least gradient}},
J. Reine Angew. Math. \textbf{430} (1992), 35--60.

\bibitem{Tkachev}
V. G. Tkachev, \emph{\href{https://doi.org/10.1007/s10455-008-9127-7}{Disjoint minimal graphs}},
Ann. Global Anal. Geom. \textbf{35} (2009), no.~2, 139--155.

\bibitem{Weitsman}
A. Weitsman, \emph{Remarks on the disjoint minimal graphs
conjecture}, preprint, 2026,
\href{https://arxiv.org/abs/2610.15736}{arXiv:2610.15736}.

\bibitem{Zhou}
L. Zhou, \emph{\href{https://doi.org/10.2140/pjm.2012.257.503}{Two-dimensional disjoint minimal graphs}},
Pacific J. Math. \textbf{257} (2012), no.~2, 503--510.

\bibitem{Zuniga}
A. Zuniga, \emph{\href{https://doi.org/10.1016/j.na.2018.07.011}{Continuity of minimizers to weighted least
gradient problems}}, Nonlinear Anal. \textbf{178} (2019), 86--109.

\end{thebibliography}
\end{document}